\documentclass[11pt,reqno,letterpaper]{amsart}
\usepackage[T1]{fontenc}
\usepackage{lmodern}
\usepackage{amsmath,amssymb,mathtools}
\usepackage[letterpaper,hcentering,textwidth=6.54in,textheight=9.60in,headheight=14pt,headsep=17pt]{geometry}
\usepackage[expansion=false]{microtype}
\usepackage{iftex}
\ifPDFTeX
  \input{glyphtounicode}
\fi
\newtheorem{maintheorem}{Theorem}
\newtheorem{theorem}{Theorem}[section]
\newtheorem{lemma}[theorem]{Lemma}
\newtheorem{proposition}[theorem]{Proposition}
\numberwithin{equation}{section}
\allowdisplaybreaks[2]
\title[The equilateral triangle and a conjecture of P\'olya]{The equilateral triangle, interaction energy,\\ and a conjecture of P\'olya}

\author{Senping Luo}
\author{Boyi Shi}
\author{Bingbing Xie}
\address[S. Luo]{School of Mathematics and Statistics, Jiangxi Normal University, Jiangxi Applied Mathematical Research Center, \newline Nanchang~330022,~China}

\address[B. Shi]{School of Mathematics and Statistics, Jiangxi Normal University, Jiangxi Applied Mathematical Research Center, \newline Nanchang~330022,~China}

\address[B. Xie]{School of Mathematics and Statistics, Jiangxi Normal University, Jiangxi Applied Mathematical Research Center, \newline Nanchang~330022,~China}

\email[S. Luo]{luosp1989@163.com}
\email[B. Shi]{sby1121656811@163.com}
\email[B. Xie]{xiebb2074@163.com}

\date{}
\begin{document}

\begin{abstract}
We minimize the mean \(p\)th power of the distance between two points
in a planar convex body of prescribed perimeter, \(1<p\le2\).
We find a critical exponent \(p_*\approx1.3407086458\).
For \(1<p<p_*\) there is no minimizer. For \(p_*\le p\le2\)
the equilateral triangle is the unique minimizer up to rigid motions.
At \(p=2\) we prove P\'olya's 1961 conjecture~\cite{Polya61}
\(A(K)P(K)^2\le108I(K)\) for the polar moment of inertia about the centroid.
\end{abstract}
\maketitle

\section{Introduction}

For a planar convex body \(K\) of area \(A(K)\) and perimeter \(P(K)\),
P\'olya~\cite[pp.~233--234, Theorem~I and Conjecture~I]{Polya61}
proved the lower bound and conjectured the upper bound in
\[
 48<\frac{A(K)P(K)^2}{I(K)}\le108,\qquad
 I(K)=\int_K |x-g(K)|^2\,dx,\quad g(K)=\frac1{A(K)}\int_K x\,dx .
\]
Here \(I(K)\) is the polar moment of inertia about the centroid \(g(K)\).
The quotient is \(8\pi^2\) for a disk and \(108\) for an equilateral triangle.
For two perpendicular axes of symmetry, Gastaldello, Henrot and
Lucardesi~\cite[Theorem~5.1]{GHL} proved the sharp bound \(96\), attained
only by rhombi. The AIM report~\cite[p.~5]{AIM} records the triangle case
and asks for the general bound. See also Martinet and Ftouhi~\cite[\S5.1.1]{MF}.

We prove the upper bound by minimizing powers of the distance.
For \(p>-2\) and \(L>0\) let
\begin{equation}\label{problem}
 E_p(K)=\frac{1}{A(K)^2}\iint_{K\times K} |x-y|^p\,dx\,dy,\qquad
 m(p,L)=\inf_{P(K)=L}E_p(K),
\end{equation}
where \(K\subset\mathbb R^2\) is compact and convex with nonempty
interior. Expanding the square gives the identity
of Hadwiger~\cite[Part~I, (8)]{Hadwiger}
\begin{equation}\label{pairid}
 E_2(K)=\frac{2}{A(K)}\int_K|x|^2\,dx-2|g(K)|^2
       =\frac{2I(K)}{A(K)} .
\end{equation}
Thus P\'olya's upper bound is equivalent to \(m(2,L)=L^2/54\).
At \(p=1\), Bonnet, Gusakova, Th\"ale and Zaporozhets~\cite[Theorem~1]{BGTZ}
proved \(m(1,L)=7L/60<E_1(K)\) for \(P(K)=L\), since the first
intrinsic volume in the plane is \(P(K)/2\). Thin rhombi approach this
value. We use \(p=1\) for interpolation.

At fixed area and number of sides, Bogosel, Bucur and
Fragal\`a~\cite[Theorem~5]{BBF} proved that regular polygons minimize
the double integral in \eqref{problem} for \(p=2,4\). For decreasing radial
kernels, Bonacini, Cristoferi and Topaloglu~\cite{BCT} proved maximality
of the equilateral triangle and the square among triangles and
quadrilaterals of fixed area, respectively.

At fixed perimeter \(L\) the area can tend to zero. For \(1\le p\le2\)
we compare thin rhombi \(Q\) with the equilateral triangle \(\Delta_L\) using
\begin{equation}\label{bench}
 \begin{aligned}
 \lim_{A(Q)\to0}E_p(Q)&=C_p\,(L/2)^p,\qquad
 C_p=\frac{8(4-2^{-p})}{(p+1)(p+2)(p+3)(p+4)},\\
 E_p(\Delta_L)&=
 \frac{24(L/3)^p}{(p+2)(p+3)(p+4)}
 \int_0^1(1-t+t^2)^{p/2}\,dt .
 \end{aligned}
\end{equation}

\begin{maintheorem}[Minima of the average \(p\)-th interaction energy]\label{main}
For \(L>0\) consider minimizing
\[
 E_p(K)=\frac1{A(K)^2}\iint_{K\times K}|x-y|^p\,dx\,dy,
 \qquad 1<p\le2,
\]
among planar convex bodies \(K\) of perimeter \(L\).

There exists a critical exponent determined by the following equation:
\begin{equation}\label{pzero}
 3(p+1)\left(\frac23\right)^p
 \int_0^1(1-t+t^2)^{p/2}\,dt=4-2^{-p}.
\end{equation}
Numerically, \(p_*\approx1.340708645838774891\). The following assertions hold.
\begin{enumerate}
\item If \(1<p<p_*\), there is no minimizer.
\item If \(p_*\le p\le2\), the equilateral triangle \(\Delta_L\) is the unique
minimizer up to rigid motions.
\end{enumerate}
\noindent At \(p=2\), we obtain P\'olya's Conjecture~I~\cite[p.~234]{Polya61},
\begin{equation}\label{polya}
 A(K)P(K)^2\le108I(K).
\end{equation}
Equality holds precisely for equilateral triangles.
\end{maintheorem}

We use Hausdorff distance \(d_{\rm H}\) for convergence and local minimality.
We write \(ds_x\) for arclength and \(s_+=\max\{s,0\}\).

\medskip
\noindent\emph{Outline of the proof.}
In Section~\ref{secendpoint} we prove \eqref{polya} by integrating
the Sachs--Hall inequality over inner parallel curves. Concavity of
\(\sqrt{A(K_t)}\) makes \(P(K_t)/\sqrt{A(K_t)}\) nondecreasing.

For \(1<p\le2\) we use triangular profiles to find the sharp segment
limit and show that \(\Delta_L\) is the only local minimizer among
triangles (Section~\ref{secproj}). We then reduce local minimizers to
polygons and use the full second variation to exclude four or more
sides (Sections~\ref{secpoly} and~\ref{secquad}). We compare the two
energies in \eqref{bench} in Section~\ref{secmainproof} and prove
uniform stability in Section~\ref{secstability}.

\section{P\'olya's conjecture}\label{secendpoint}

\begin{proof}[Proof of \eqref{polya}]
We prove both bounds, \(108\) and \(96\). By Sachs~\cite{Sachs,Sachs60}
and Hall~\cite[(9)]{Hall}, for any planar convex body \(C\) and \(z\in\mathbb R^2\),
\begin{equation}\label{wire}
 \int_{\partial C}|x-z|^2\,ds_x\ge\frac{P(C)^3}{c},
 \qquad
 c=\begin{cases}
 54&\text{in general},\\
 48&\text{if \(C\) is centrally symmetric}.
 \end{cases}
\end{equation}
Equality requires \(z\) to be the boundary centroid and \(C\) to be
an equilateral triangle for \(c=54\) or a parallelogram for \(c=48\),
and conversely. See also~\cite[\S1]{FLL} and Csat\'o, Giovagnoli and Roy~\cite[p.~2]{CGR}.

For \(r\) the inradius, let \(K_t=\{x\in K:\operatorname{dist}(x,\partial K)\ge t\}\).
The distance has unit gradient almost everywhere in \(K\), so coarea
gives, for \(f\in C(K)\),
\begin{equation}\label{coarea}
 \int_{K_t}f(x)\,dx=\int_t^r\int_{\partial K_u}f(x)\,ds_x\,du
 \qquad(0\le t<r).
\end{equation}
The inclusion \((1-\lambda)K_s+\lambda K_t\subseteq K_{(1-\lambda)s+\lambda t}\)
for \(s,t\in[0,r)\), \(\lambda\in[0,1]\), gives concavity of
\(\sqrt{A(K_t)}\) and \(P(K_t)\) by Brunn--Minkowski and Cauchy's formula.
Both are continuous at zero since \(K_t\to K\). By \eqref{coarea},
\[
 \frac d{dt}A(K_t)=-P(K_t),\qquad
 \frac{P(K_t)}{\sqrt{A(K_t)}}=-2\frac d{dt}\sqrt{A(K_t)}
 \ge\frac{P(K)}{\sqrt{A(K)}}\qquad(0\le t<r)
\]
with right derivatives at zero. See also Richter and Saor\'in
G\'omez~\cite[Theorem~3.4]{RSG}.

Inner parallel sets preserve central symmetry. By \eqref{wire} and \eqref{coarea},
\begin{equation}\label{deficit}
\begin{aligned}
 I(K)&=\int_0^r\int_{\partial K_t}|x-g(K)|^2\,ds_x\,dt
 \ge\frac1c\int_0^r P(K_t)^3\,dt\\
 &\ge\frac{P(K)^2}{cA(K)}\int_0^r P(K_t)A(K_t)\,dt
 =\frac{A(K)P(K)^2}{2c}.
\end{aligned}
\end{equation}
Equality in \eqref{deficit} implies equality in \eqref{wire} for almost every
\(t\in(0,r)\). Letting such \(t\downarrow0\) gives the same two shapes
for \(K\). Equilateral triangles give equality by homothety.
For parallelograms of sides \(a,b\),
\(I(K)/A(K)-P(K)^2/96=(a-b)^2/24\), which vanishes exactly for rhombi.
\end{proof}

\section{Projections, the segment limit and triangles}\label{secproj}

We use triangular profiles to study both segment limits and stability near \(\Delta_L\).

\begin{proposition}\label{collapse}
Suppose \(P(K_j)=L\) and \(K_j\) converge to a segment.
For \(1\le p\le2\) we have \(\liminf_{j\to\infty}E_p(K_j)\ge C_p(L/2)^p\).
Normalize \(K_j\) to have diameter \([0,1]\times\{0\}\), writing
\[
 \widehat K_j=\{(x,z):0\le x\le1,\ -v_j(x)\le z\le u_j(x)\}.
\]
Then \(E_p(K_j)\to C_p(L/2)^p\) if and only if
\[
 \frac{u_j(x)+v_j(x)}{A(\widehat K_j)}
 \longrightarrow 4\min\{x,1-x\}\quad\text{uniformly on }[0,1].
\]
\end{proposition}

\begin{proposition}\label{classes}
For \(L>0\) the energies in \eqref{bench} coincide at a unique \(p_*\in(1,2)\), and
\begin{equation}\label{crossing}
 \frac{d}{dp}\log\frac{E_p(\Delta_L)}{C_p(L/2)^p}<-\frac2{25}
 \qquad(1<p<2).
\end{equation}
For \(1\le p\le2\) the infimum over triangles of perimeter \(L\) is the
smaller value in \eqref{bench}, attained exactly when \(p\ge p_*\).
For \(1<p\le2\) the only local minimizer is \(\Delta_L\), strict up to
rigid motions. There is no local minimizer at \(p=1\).
\end{proposition}

\begin{lemma}\label{localtriangle}
Let \(1<p\le2\) and \(P(K)=L\). For \(K\) near \(\Delta_L\) and some \(c(p)>0\),
\begin{equation}\label{stability}
 E_p(K)-E_p(\Delta_L)\ge c(p)L^{p-2}
 \inf_{R}\,d_{\rm H}(K,R(\Delta_L))^2 ,
\end{equation}
where \(R\) ranges over rigid motions. The power two is sharp.
\end{lemma}

\medskip
\noindent\emph{Triangular profiles.}
For \(0\le x\le1,\ 0<t<1,\ p>-1\) and real \(f\in L^2(0,1)\), put
\[
 T_t(x)=2\min\left\{\frac xt,\frac{1-x}{1-t}\right\},\qquad
 D_p(f(x))=\iint_{[0,1]^2}|x-y|^p f(x)f(y)\,dx\,dy .
\]
With \(T_0(x)=2(1-x)\) and \(T_1(x)=2x\),
\(\int_0^1 T_t(x)\,dx=1\) for \(0\le t\le1\).
In particular \(T_{1/2}(x)=4\min\{x,1-x\}\).
For a compactly supported finite signed measure \(\mu\) of mass zero in
\(\mathbb R^m\),
\begin{equation}\label{neg}
 \iint_{\mathbb R^m\times\mathbb R^m}|x-y|^p\,d\mu(x)\,d\mu(y)\le0
 \qquad(1\le p\le2).
\end{equation}
At \(p=2\) the integral equals \(-2|\int_{\mathbb R^m} x\,d\mu(x)|^2\).
For \(1\le p<2\), rotation and scaling give
\[
 \int_{\mathbb R^m}\frac{1-\cos(\xi\cdot(x-y))}{|\xi|^{m+p}}\,d\xi
 =|x-y|^p\int_{\mathbb R^m}\frac{1-\cos\xi_1}{|\xi|^{m+p}}\,d\xi .
\]
The last integral is finite and positive. Integrating over
\(\mathbb R^m\times\mathbb R^m\) against \(d\mu(x)\,d\mu(y)\) gives
\(-|\int_{\mathbb R^m}e^{i\xi\cdot x}\,d\mu(x)|^2\) in the numerator.
The same identity for \(|\mu|\) justifies Fubini.

\medskip
\noindent\emph{Intersections of translates.}
For a triangle \(T\) and continuous \(\Phi(w)\) homogeneous of degree \(p\ge0\),
\begin{equation}\label{difftriangle}
 \iint_{T\times T}\Phi(x-y)\,dx\,dy
 =\frac{2A(T)}{(p+3)(p+4)}\int_{T-T}\Phi(w)\,dw .
\end{equation}
Indeed, for vertices \(v_0,v_1,v_2\) write
\(w=\sum_{i=0}^2 d_i v_i\), \(\sum_{i=0}^2 d_i=0\).
In barycentric coordinates \(T\cap(T+w)\) is given by
\(\lambda_i\ge(d_i)_+\), \(0\le i\le2\). Its area is \((1-r)^2 A(T)\) for
\(r=\sum_{i=0}^2(d_i)_+\le1\), and zero otherwise. Thus
\(r=1\) on \(\partial(T-T)\). Apply Fubini and integrate along rays,
using \((p+2)\int_0^1 r^{p+1}(1-r)^2\,dr=2/((p+3)(p+4))\).

\begin{lemma}\label{projderiv}
Every nonnegative concave function \(f(x)\) on \([0,1]\)
has a representation
\[
 f(x)=\int_{[0,1]}T_t(x)\,d\lambda(t)\qquad(0<x<1),
 \quad\lambda\ge0,\quad\lambda([0,1])=\int_0^1 f(x)\,dx .
\]
If \(\lambda([0,1])=1\) and \(1\le p\le2\), then
\(D_p(T_{1/2}(x))=C_p\) and, with a sharp coefficient of at least \(1/9\),
\begin{equation}\label{tentgap}
 D_p(f(x))-C_p\ge
 \frac{32(p-1+2^{-p})}{(p+1)(p+2)(p+3)(p+4)}
 \int_{[0,1]}(t-1/2)^2\,d\lambda(t).
\end{equation}
\end{lemma}

\begin{proof}
We use the Dirichlet Green function
\(\min\{x,t\}-xt=t(1-t)T_t(x)/2\) on \((0,1)\).
With \(\nu=-d^2 f/dx^2\) in distributions, we have for \(0<x<1\),
\[
 f(x)=(1-x)f(0+)+xf(1-)+
 \frac12\int_{(0,1)} t(1-t)T_t(x)\,d\nu(t) .
\]
This follows by monotone convergence of the Green kernels on
\((\varepsilon,1-\varepsilon)\) as \(\varepsilon\downarrow0\).
The endpoint terms are multiples of \(T_0(x),T_1(x)\). Integration over \(0<x<1\) gives the mass.

For mass one, \eqref{neg} gives
\[
 D_p(f(x))=\int_{[0,1]}\!\big(D_p(T_t(x))-D_p(T_t(x)-f(x))\big)\,d\lambda(t)
 \ge \int_{[0,1]} D_p(T_t(x))\,d\lambda(t).
\]
For \(0<t<1\), the triangle with vertices \((0,0),(1,0),(t,1)\)
has profile \(T_t(x)\). Slicing its difference body at heights
\(\pm h\), \(0\le h\le1\), in \eqref{difftriangle} gives
\begin{equation}\label{tentmoment}
\begin{aligned}
 D_p(T_t(x))&=\frac8{(p+3)(p+4)}
 \int_0^1\int_{th-1}^{1-(1-t)h}|s|^p\,ds\,dh\\
 &=\frac{8(1-t^{p+3}-(1-t)^{p+3})}
 {t(1-t)\prod_{j=1}^4(p+j)}\\
 &=\frac8{(p+1)(p+4)}\iint_{[0,1]^2}(tx+(1-t)y)^{p+1}\,dx\,dy .
\end{aligned}
\end{equation}
The last formula extends to \(0\le t\le1\), with value \(C_p\)
at \(1/2\). Since
\[
 \frac{d^2}{dt^2}D_p(T_t(x))
 =\frac{8p}{p+4}\iint_{[0,1]^2}(x-y)^2(tx+(1-t)y)^{p-1}\,dx\,dy
\]
is concave and symmetric about \(1/2\), it is nonincreasing on
\([1/2,1]\). By Taylor's formula with integral remainder,
\((D_p(T_{1/2+h}(x))-C_p)/h^2\) is nonincreasing for \(0<h\le1/2\).
Its minimum \(4(D_p(T_1(x))-C_p)\) gives \eqref{tentgap}, sharp for \(T_1(x)\).
Half the second derivative at \(t=0\) bounds its coefficient below by
\(4(p^2+2)/(3(p+1)(p+2)(p+4))\ge1/9\), since
\((2-p)(p^2-3p+8)\ge0\).
\end{proof}

\medskip
\noindent\emph{Length of a concave graph.}
For \(b\ge0\), \(0\le t\le1\), put \(L_b(t)=\sqrt{t^2+b^2}+\sqrt{(1-t)^2+b^2}\).
Let \(h(x)\) be continuous and concave on \([0,1]\) with zero endpoint
values, represented by \(\nu\) of mass \(m>0\) in Lemma~\ref{projderiv}.
Then
\begin{equation}\label{arc}
\begin{aligned}
 \int_0^1\!\sqrt{1+\left(\frac{dh}{dx}(x)\right)^2}\,dx
 &\le \frac1m\int_{[0,1]}L_{2m}(t)\,d\nu(t)\\
 &\le\min\left\{2m+\sqrt{1+4m^2},\
 \sqrt{1+16m^2}+8\int_{[0,1]}(t-1/2)^2\,d\nu(t)\right\}.
\end{aligned}
\end{equation}
Since \(\nu(\{0,1\})=0\) and \(\int_0^1|\frac{dT_t}{dx}(x)|\,dx=4\)
for \(0<t<1\), differentiate the representation weakly and apply
Jensen with \(d\nu(t)/m\) on \((0,1)\).
Then use \(1\le L_b(t)\le L_b(0)\) by convexity and
\[
 L_b(t)^2-L_b(1/2)^2=(2t-1)^2(1-L_b(t)^{-2})
 \le(2t-1)^2\,\frac{2b}{L_b(0)} .
\]
The last bound in \eqref{arc} also holds for \(m=0\).

\medskip
\begin{proof}[Proof of Proposition~\ref{collapse}]
Write \(K=\widehat K_j\) and suppress \(j\). The section endpoints
\(-v(x),u(x)\) vanish at \(0,1\) by maximality of the diameter.
Thus \(u(x),v(x)\) are nonnegative, concave and continuous on \([0,1]\).
For \(a=A(K)=\int_0^1(u(x)+v(x))\,dx\) put
\begin{equation}\label{thinparameters}
 \lambda=\frac1a\int_0^1 u(x)\,dx,\qquad
 \delta=D_p\!\left(\frac{u(x)+v(x)}a\right)-C_p .
\end{equation}
For \(f_1(x)=u(x)/a-\lambda T_{1/2}(x)\) and
\(f_{-1}(x)=(1-\lambda)T_{1/2}(x)-v(x)/a\) we claim
\begin{equation}\label{profilebound}
\begin{aligned}
 \sum_{i\in\{-1,1\}}\max_{0\le x\le1}|f_i(x)|&\le12\sqrt\delta,\qquad
 \left(\sum_{i\in\{-1,1\}}\|f_i\|_{L^2(0,1)}\right)^2\le48\delta,\\
 \sum_{i\in\{-1,1\}}\int_0^1|f_i(x)+f_i(1-x)|\,dx&\le144\delta .
\end{aligned}
\end{equation}
Indeed the measures for \(u(x)/a,v(x)/a\) have masses
\(\lambda,1-\lambda\) and their sum \(\nu\) satisfies
\(\int_{[0,1]}(t-1/2)^2\,d\nu(t)\le9\delta\) by \eqref{tentgap}.
For \(t=1/2-h\), \(0<h<1/2\), the difference \(T_t(x)-T_{1/2}(x)\)
is linear between the knots \(0,t,1/2,1\) with values
\(0,4h,-4h/(1+2h),0\). Thus, also by reflection,
\[
 \begin{aligned}
 \int_0^1|T_t(x)-T_{1/2}(x)|^2\,dx&=\frac{16h^2}{3(1+2h)},\\
 \int_0^1 |T_t(x)+T_t(1-x)-2T_{1/2}(x)|\,dx&=\frac{16h^2}{(1+2h)^2}.
 \end{aligned}
\]
The negative part in the second identity is \(8(h/(1+2h)-|x-1/2|)_+\).
The triangle inequality and \(\int_{[0,1]}|t-1/2|\,d\nu(t)\le3\sqrt\delta\)
give \eqref{profilebound}. For \(p=2\), \(u(x)=aT_t(x)\), \(v(x)=0\)
and small \(a\), \eqref{tentmoment} gives \(\delta=h^2/9\), so \(12\) is sharp.

Concavity gives \(\max_{0\le x\le1}u(x)+\max_{0\le y\le1}v(y)\le2\int_0^1(u(x)+v(x))\,dx=2a\).
Subadditivity of \(r^{p/2}\) gives \(0\le E_p(K)-C_p-\delta\le(2a)^p\).
Now \(a\to0\) and \(E_p(K_j)/E_p(\widehat K_j)=(\operatorname{diam}K_j)^p\to(L/2)^p\).
Thus equality means \(\delta\to0\), equivalent to the stated convergence
by \eqref{profilebound} and continuity of \(D_p\).
\end{proof}

In the equality case \eqref{profilebound} gives, along a subsequence and uniformly on \([0,1]\),
\begin{equation}\label{profiles}
 \frac{u_j(x)}{A(\widehat K_j)}\longrightarrow\lambda T_{1/2}(x),\qquad
 \frac{v_j(x)}{A(\widehat K_j)}\longrightarrow(1-\lambda)T_{1/2}(x)
 \qquad(0\le\lambda\le1).
\end{equation}
Rescaling to perimeter \(L\) as \(a\downarrow0\) realizes all limits via
\begin{equation}\label{doubletent}
 K_\lambda(a)=\operatorname{conv}\{(0,0),(1,0),(1/2,2a\lambda),
                          (1/2,-2a(1-\lambda))\},\qquad 0<a<1/4.
\end{equation}
These bodies have diameter one, area \(a\) and sections
\([-a(1-\lambda)T_{1/2}(x),a\lambda T_{1/2}(x)]\), \(0\le x\le1\).
They are triangles for \(\lambda=0,1\) and rhombi for \(\lambda=1/2\).

\medskip
\noindent\emph{Two section formulas.}
For \(\theta,s\in\mathbb R\) put \(e_\theta=(\cos\theta,\sin\theta)\),
\([b(\theta),b(\theta)+w(\theta)]=\{x\cdot e_\theta:x\in K\}\) and
\[
 \ell_\theta(s)=\mathcal H^1\{x\in K:x\cdot e_\theta=s\},\qquad
 f_\theta(t)=\frac{w(\theta)}{A(K)}
 \ell_\theta\big(b(\theta)+tw(\theta)\big)\quad(0\le t\le1).
\]
For the unit tangent \(\tau(x)\) and \(q>-1\),
\begin{equation}\label{angular}
 w(\theta)=\frac12\int_{\partial K}|\tau(x)\cdot e_\theta|\,ds_x,\qquad
 E_q(K)=\frac{\int_0^\pi w(\theta)^q D_q(f_\theta(t))\,d\theta}
                   {\int_0^\pi|\cos\theta|^q\,d\theta} .
\end{equation}
Projection covers almost every value twice on \(\partial K\).
For the second identity slice twice and use rotational invariance of
\(\int_0^\pi|(x-y)\cdot e_\theta|^q\,d\theta\) for \(x\ne y\).

Since \(f_\theta(t)\) is concave and \(\int_0^\pi w(\theta)\,d\theta=P(K)\),
Lemma~\ref{projderiv}
and Jensen's inequality give, for \(1\le p\le2\),
\begin{equation}\label{projlower}
 \frac{E_p(K)}{P(K)^p}\ge\frac{C_p}{\pi^{p-1}\int_0^\pi|\cos\theta|^p\,d\theta},
 \qquad \frac{E_1(K)}{P(K)}\ge\frac7{60}.
\end{equation}

Integrating along the chords instead gives, for \(q>-2\),
\begin{equation}\label{chord}
 (q+2)(q+3) A(K)^2 E_q(K)
 =\int_0^{2\pi}\!\int_{\mathbb R}\ell_\theta(s)^{q+3}\,ds\,d\theta .
\end{equation}
Indeed, in polar coordinates \(x-y=r e_\theta^\perp\), a chord of length
\(\ell\) contributes
\(\int_0^\ell r^{q+1}(\ell-r)\,dr=\ell^{q+3}/((q+2)(q+3))\).
Apply Jensen's inequality with weight
\(\ell_\theta(s)^3\,ds\,d\theta/(6A(K)^2)\) on \([0,2\pi]\times\mathbb R\).
By \eqref{chord} at \(q=0,1\) and \eqref{projlower},
\begin{equation}\label{chordlower}
 E_p(K)\ge\frac{6(2E_1(K))^p}{(p+2)(p+3)}
 \ge\frac{6(7P(K)/30)^p}{(p+2)(p+3)}
 \ge\frac{7\cdot6^{1-p}P(K)^p}{15(p+3)}\qquad(1\le p\le2).
\end{equation}
Indeed \((7/5)^{p-1}\ge1+(p-1)/3\) since \(\log(7/5)>1/3\).

\medskip
\noindent\emph{Triangles and the critical exponent.}
We apply \eqref{difftriangle} with \(\Phi(w)=|w|^p\).
The outgoing side vectors \(b,c\) at each vertex span a triangle
with vertices \(0,b,c\). These three triangles and their negatives
tile \(T-T\). With \(z=\pm r((1-t)b+tc)\), \(0\le r,t\le1\),
\(dz=2A(T)r\,dr\,dt\), we obtain, with \(a_{i+3}=a_i\) for the side lengths,
\begin{equation}\label{tri-form}
 E_p(T)=\frac{8}{(p+2)(p+3)(p+4)}
 \sum_{i=1}^3\int_0^1
 \big((1-t)a_i^2+ta_{i+1}^2-t(1-t)a_{i+2}^2\big)^{p/2}\,dt .
\end{equation}
See also Reichenwallner~\cite[Proposition~4]{Reich}.
Taking \(a_i=L/3\) gives \eqref{bench} for \(\Delta_L\).
To prove \eqref{crossing} we write
\[
 \frac{E_p(\Delta_L)}{C_p(L/2)^p}
 =3\left(\frac23\right)^p
 \frac{\displaystyle\int_0^1(1-t+t^2)^{p/2}\,dt}
 {2\displaystyle\int_0^1 t^p\,dt+2\displaystyle\int_{1/2}^1 t^p\,dt}.
\]
By H\"older's inequality the numerator and denominator of the last
fraction are log convex in \(p\). Evaluating their logarithmic
derivatives at \(2\) and \(1\), respectively, we obtain
\[
 \frac d{dp}\log\frac{E_p(\Delta_L)}{C_p(L/2)^p}
 \le \frac12-\log\frac32-\frac{\log2}{7}
 -\frac35\int_0^1 t(1-t)(1-t+t^2)\,dt
 <-\frac2{25}.
\]
Here \(\log(1-t+t^2)\le-t(1-t)\) and
\(\log(3/2)+(\log2)/7>2/5+2/375+2/21>1/2\).
For integers \(N\ge0\) we use
\begin{equation}\label{logbound}
 0\le\log\frac{1+z}{1-z}-2\sum_{j=0}^N\frac{z^{2j+1}}{2j+1}
 \le\frac{2z^{2N+3}}{(2N+3)(1-z^2)}\qquad(0\le z<1).
\end{equation}
At \(p=1\) we apply Jensen's inequality to the norm of
\((|t-1/2|,\sqrt3/2)\) to get
\(\int_0^1\sqrt{1-t+t^2}\,dt\ge\sqrt{13}/4>7/8\).
Thus the ratio in \eqref{crossing} exceeds one at \(p=1\) and equals
\(8/9\) at \(p=2\), proving existence and uniqueness in \eqref{pzero}.

To locate \(p_*\) we write \(2^{-p}=(2/3)^p(3/4)^p\).
Since \(\left|\binom qk\right|\le1\) for \(k\ge2\) and \(1/2\le q\le2\),
\begin{equation}\label{appchord}
 \left|(1-u)^q-\sum_{k=0}^{48}(-1)^k\binom qk u^k\right|
 \le\frac1{2\cdot3^{48}}\qquad(0\le u\le1/3).
\end{equation}
We take \((q,u)=(p,1/3),(p,1/4),(p/2,t(1-t))\) and use
\(\int_0^1t^k(1-t)^k\,dt=(k!)^2/(2k+1)!\). Rational arithmetic gives
\[
 10^{21}\left(3(p+1)(2/3)^p\int_0^1(1-t+t^2)^{p/2}\,dt-4+2^{-p}\right)
 \in\begin{cases}
 (12,13),&p=1.3407086458387748913,\\
 (-40,-39),&p=1.3407086458387748914 .
 \end{cases}
\]

\medskip
\noindent\emph{Reduction to isosceles triangles.}
We use the following comparison for three sides here and two in
Section~\ref{secquad}. For \(m\ge2\) let \(x_k(t)>0\),
\(0\le k<m\), be differentiable squared lengths and put
\(Q_b(t)=\sum_{k=0}^{m-1}x_k(t)^{b/2}\).

If \(Q_{2j}(t)\) is constant for \(1\le j<m\), then at distinct
squares, for each real \(b\),
\begin{equation}\label{powers}
 \frac{dQ_b}{dt}(t)=b\prod_{j=1}^{m-1}\frac{2j-b}{2j-1}\,
 \xi^{(b-1)/2}\frac{dQ_1}{dt}(t)
\end{equation}
for some \(\xi\) between the extreme squares. For nonzero velocity,
its orthogonal complement consists of evaluations of polynomials of
degree at most \(m-2\) at the squares, by differentiation and dimension.
For
\(g(x)=\frac{dQ_1}{dt}(t)x^{b/2}-\frac{dQ_b}{dt}(t)\sqrt x\),
the values of \(\frac{dg}{dx}(x)\) belong to this space. Subtract
the polynomial and apply Rolle's theorem \(m-1\) times to get
\(\frac{d^mg}{dx^m}(\xi)=0\), proving \eqref{powers}.

Rotate \(\Delta_3\) from a horizontal base through \(t/6\) and stretch
the two axes by \(\sqrt{1+\rho},\sqrt{1-\rho}\), respectively.
By principal axes and symmetry, the images \(T_{\rho,t}\),
\(0\le\rho<1,\ 0\le t\le\pi\), exhaust all triangles up to similarity.

\begin{lemma}\label{trirot}
For \(1\le p\le2\) and \(0<\rho<1\),
\(E_p(T_{\rho,t})/P(T_{\rho,t})^p\) increases strictly on \([0,\pi]\).
\end{lemma}

\begin{proof}
The squared side lengths \(x_k(t)=1+\rho\cos((t+2k\pi)/3)\),
\(0\le k\le2\), define \(Q_b(t)\) for all \(t\in\mathbb R\).
We have \(P(T_{\rho,t})=Q_1(t)\le3\) since \(Q_2(t)=3\), and
\[
 E_p(T_{\rho,t})=
 \frac8{3\sqrt3(p+2)(p+3)(p+4)}
 \int_{-\pi}^{\pi} W(v)Q_p(t-v)\,dv,\qquad
 W(v)=\left(\frac{\cos(\pi/6)}{\cos((\pi-|v|)/6)}\right)^{p+2}.
\]
In \eqref{difftriangle} the Jacobian cancels the area factor.
For \(|\alpha|\le\pi/6\), the six directions \(\alpha+k\pi/3\),
\(0\le k\le5\), in \(\Delta_3-\Delta_3\) share the radial range
\(0\le r\le\cos(\pi/6)/\cos(\pi/6-|\alpha|)\).
The \(p\)-th powers of the stretch factors sum to \(2Q_p(t+6\alpha)\).
Set \(v=-6\alpha\).

For \(0<t<\pi\) the three squares are distinct,
\(Q_4(t)=3+3\rho^2/2\) and \(\frac{dQ_6}{dt}(t)=-3\rho^3\sin t/4\).
Thus \eqref{powers} for \(m=3\) gives \(\frac{dQ_1}{dt}(t)<0\),
\(\frac{dQ_b}{dt}(t)\ge0\) for \(b\le0\) and, since \(x_k(t)<2\),
\[
 0\le f(t):=-\frac{dQ_p}{dt}(t)
 \le -p(2-p)\frac{4-p}3\,2^{(p-1)/2}\frac{dQ_1}{dt}(t).
\]
Hence \(f(t)\) is concave on \([0,\pi]\), since direct differentiation gives
\[
 36\frac{d^2 Q_p}{dt^2}(t)
 =2p(p-1)Q_{p-2}(t)+p(2-p)(1-\rho^2)Q_{p-4}(t)-p^2Q_p(t).
\]
By oddness and \(2\pi\)-periodicity of \(f(t)\), its derivative is even
and periodic. For \(0\le t,s\le\pi\), \(\cos(t+s)\le\cos(t-s)\), so
concavity on \([0,\pi]\) gives \(\frac{df}{dt}(t+s)\le\frac{df}{dt}(t-s)\).
Integration over \(0\le s\le v\le\pi\) yields \(f(t+v)+f(t-v)\le2f(t)\).
Since \(\int_{-\pi}^{\pi}f(s)\,ds=0\) and \(1/2<W(\pi)\le W(v)\le1\),
pairing \(v,-v\) gives
\[
 \int_{-\pi}^\pi W(v)f(t-v)\,dv
 \le f(t)\int_{-\pi}^\pi(W(v)-W(\pi))\,dv
 \le\frac12 f(t)\int_{-\pi}^\pi W(v)\,dv .
\]
Since \(Q_p(t)\ge2^{p/2-1}Q_2(t)=3\cdot2^{p/2-1}\) and \(Q_1(t)\le3\),
\[
 -\frac d{dt}\log E_p(T_{\rho,t})
 \le\frac{2^{1-p/2}}6 f(t)
 \le-\frac{p(2-p)}{\sqrt2}\frac d{dt}\log Q_1(t)
 <-p\frac d{dt}\log Q_1(t).\qedhere
\]
\end{proof}

Scaling \(T_{\rho,0}\) to base one gives the isosceles triangle \(S_s\)
with equal sides \(s=\sqrt{(1-\rho/2)/(1+\rho)}\), \(1/2<s\le1\).

\begin{lemma}\label{triiso}
For \(1\le p\le2\), \(E_p(S_s)/(1+2s)^p\) has no local minimum
in \(1/2<s<1\). It increases strictly for \(p=1\).
For \(1<p\le2\) the quotient extends to a \(C^1\) function on \([1/2,1]\).
If its right derivative at \(1/2\) is positive, it has exactly one
interior critical point, a strict maximum. Otherwise it decreases strictly.
\end{lemma}

\begin{proof}
We obtain \(S_s\) by scaling the vertical coordinate of \(S_1\) by \(\sqrt{(4s^2-1)/3}\).
By \eqref{difftriangle}, for \(z=(z_1,z_2)\), \(1/2<s\le1\) and \(0\le j\le3\),
\[
 I_j(s)=\frac{2}{A(S_1)(p+3)(p+4)}\int_{S_1-S_1}
 \left(\tfrac43 z_2^2\right)^j
 \left(z_1^2+\tfrac{4s^2-1}3 z_2^2\right)^{p/2-j}\,dz
\]
satisfies \(I_0(s)=E_p(S_s)\) and
\(\frac{dI_j}{ds}(s)=(p-2j)sI_{j+1}(s)\) for \(0\le j\le2\).
Locally in \(s\) the integrands are bounded by \(C|z|^p\) and extend by zero at \(z=0\).
Rotational symmetry gives \(I_1(1)=I_2(1)=2I_0(1)/3\), since
\(\frac13\sum_{k=0}^2(\frac43\sin^2(\theta+2k\pi/3))^j=2/3\) for \(j=1,2\).
Strict Cauchy--Schwarz gives
\[
 \frac d{ds}\left(\frac{I_1(s)}{I_2(s)}-s^2\right)
 =(4-p)s\left(\frac{I_1(s)I_3(s)}{I_2(s)^2}-1\right)>0
\]
as the two forms are not proportional. Now
\[
 H(s):=\frac{(1+2s)^{p+1}}p\frac d{ds}\frac{E_p(S_s)}{(1+2s)^p}
 =s(1+2s)I_1(s)-2I_0(s),\qquad H(1)=0 .
\]
It follows that
\[
 \frac1{(1+2(2-p)s)I_2(s)}\frac{dH}{ds}(s)
 =\frac{I_1(s)}{I_2(s)}-s^2+\frac{(p-1)s^2}{1+2(2-p)s}
\]
increases strictly to \((p-1)/(5-2p)\). Thus \(H(s)>0\) on
\((1/2,1)\) for \(p=1\). For \(p>1\), \(I_1(s)\) extends continuously
to \(1/2\) by domination by \(\frac43z_2^2|z_1|^{p-2}\) in the integral,
giving the \(C^1\) extension. Now \(H(s)<0\) near \(1\), and its
derivative changes sign at most once, from negative to positive.
Hence \(H(s)\) crosses zero exactly once in \((1/2,1)\) if \(H(1/2)>0\)
and is strictly negative there otherwise.
\end{proof}

\begin{proof}[Proof of Proposition~\ref{classes}]
The cosines for \(k=0,1,2\) have mean zero and mean square \(1/2\), so
\(Q_b(t)/3=1+b(b-2)\rho^2/16+O(\rho^3)\) uniformly in \(t\)
for \(b=1,p\). The formulas in the proof of Lemma~\ref{trirot} give
\begin{equation}\label{triquadratic}
 \frac{E_p(T_{\rho,t})}{P(T_{\rho,t})^p}
 =\frac{E_p(\Delta_3)}{3^p}
 \left(1+\frac{p(p-1)}{16}\rho^2+O(\rho^3)\right).
\end{equation}
Thus \(\Delta_L\) is a strict local minimizer for \(p>1\), and
Lemma~\ref{triiso} excludes it at \(p=1\). Lemmas~\ref{trirot} and~\ref{triiso}
leave only \(s=1\) and the limit \(s\downarrow1/2\).
Since \(S_s\) has profile \(T_{1/2}(x)\), the limiting quotient is
\(C_p/2^p\) by Proposition~\ref{collapse}. Apply \eqref{crossing}.
\end{proof}

\begin{proof}[Proof of Lemma~\ref{localtriangle}]
We first compare a triangle \(T\) with its medial triangle \(M\).
For vertices \(v_1,v_2,v_3\) of \(T\) and continuous strictly convex \(F(x)\) on \(T\),
\begin{equation}\label{triangletent}
 \frac3{4A(T)}\int_T F(x)\,dx
 \le\frac1{A(T)}\int_{T\setminus M}F(x)\,dx
 <\frac14\sum_{1\le i<j\le3}\int_0^1 T_{1/2}(s)F((1-s)v_i+sv_j)\,ds .
\end{equation}
Indeed the mean of the two affine maps cycling the vertices in opposite
orders maps \(T\) onto \(M\), so \(4\int_M F(x)\,dx\le\int_T F(x)\,dx\).
At \(v_i\), \(1\le i\le3\), join the two points \((1-s)v_i+sv_j\),
\(j\in\{1,2,3\}\setminus\{i\}\), \(0<s<1/2\).
The chord mean over the affine parameter in \([0,1]\) is strictly below
the mean of the endpoint values. Integrating with weight \(2sA(T)\,ds\)
gives the second inequality.

We take \(L=3\). On a side \(x(s)\) of \(\Delta_3\) parametrized by
arclength \(0\le s\le1\), put
\[
 V(s)=\frac1{A(\Delta_3)}\int_{\Delta_3}|x(s)-y|^p\,dy-E_p(\Delta_3).
\]
The potential is strictly convex. By \eqref{triangletent} and symmetry, for \(0\le t\le1\),
\[
 0<\int_0^1 T_{1/2}(s)V(s)\,ds
 \le\int_0^1 T_t(s)V(s)\,ds
 =2\int_0^1\!\int_0^{1-u}V(tu+v)\,dv\,du .
\]
Slicing at \(s=tu+v\) gives the last equality. This integral
is convex in \(t\) and invariant under \(t\mapsto1-t\). At \(t=0,1\) it equals
\(\int_0^1V(s)\,ds=pE_p(\Delta_3)/4\), by \eqref{supportvariation}
for dilation about the centroid with normal speed \(2A(\Delta_3)/3\).

For any continuous concave \(h(s)\) vanishing at \(0,1\), with
\(m=\int_0^1h(s)\,ds\) small, we claim
\[
 \frac2{A(\Delta_3)}\int_0^1 h(s)V(s)\,ds
 \ge cm+\frac{pE_p(\Delta_3)}3
 \left(\int_0^1\sqrt{1+\left(\frac{dh}{ds}(s)\right)^2}\,ds-1\right)
\]
for some \(c>0\). By Lemma~\ref{projderiv} and \eqref{arc} it suffices
to take \(h(s)=mT_t(s)\), \(0<t<1\). After division by \(m>0\),
the length excess is \((L_{2m}(t)-1)/m\le2+2m\) and tends to zero
locally uniformly in \(0<t<1\). The claim follows by compactness,
since at the endpoints \(1/(2A(\Delta_3))=2/\sqrt3>2/3\).

As \(K\to\Delta_3\) with \(P(K)=3\), a maximal area triangle \(T\subset K\)
tends to \(\Delta_3\) by compactness and vertex approximation.
Maximality bounds each barycentric coordinate by one. Thus at most
one is negative and the three caps are disjoint.
For side \(i\) of length \(a_i\), \(1\le i\le3\), normalize the vertices to
\((0,0),(1,0),(u,v)\), with \((u,v)\to(1/2,\sqrt3/2)\).
The coordinate bounds give
\[
 0\le s\le1,\qquad -h_i(s)\le y<0,\qquad
 0\le h_i(s)\le v\min\{s/(1-u),(1-s)/u\},
\]
with \(h_i(s)\) continuous and concave. By \eqref{arc},
\[
\begin{aligned}
 A(K)-A(T)&=\sum_{i=1}^3a_i^2\int_0^1h_i(s)\,ds,\\
 3-P(T)&=\sum_{i=1}^3a_i\left(\int_0^1\!\sqrt{1+\left(\frac{dh_i}{ds}(s)\right)^2}\,ds-1\right)
 =O(A(K)-A(T)).
\end{aligned}
\]
We expand the energy over \(T\) and the caps, and \(P(T)^{-p}\) about \(P(T)=3\).
Since \(a_i\to1\) and the centred potential of \(T\) tends uniformly to \(V(s)\)
on each cap, the preceding bound gives
\[
\begin{aligned}
 E_p(K)-\frac{3^pE_p(T)}{P(T)^p}
 &=\frac2{A(\Delta_3)}\sum_{i=1}^3\int_0^1h_i(s)V(s)\,ds
 -\frac{pE_p(\Delta_3)}3(3-P(T))+o(A(K)-A(T))\\
 &\ge c(A(K)-A(T)).
\end{aligned}
\]
For \(T\) similar to \(T_{\rho,t}\), \eqref{triquadratic} gives, with a smaller \(c\),
\(E_p(K)-E_p(\Delta_3)\ge c(A(K)-A(T)+\rho^2)\).
This proves \eqref{stability}, since
\(\max_{0\le s\le1}h_i(s)\le2\int_0^1h_i(s)\,ds\) by concavity and
\(\inf_R d_{\rm H}(T,R(\Delta_3))=O(\rho+3-P(T))\) by the stretch.
The strict potential bounds and \eqref{triquadratic} are uniform
on compact subintervals of \(1<p\le2\), hence so are the constant
and neighbourhood. For \(T_{\rho,0}\) rescaled to perimeter three,
the diameter is \(1+\rho/2+O(\rho^2)\). Diameters differ by at most
twice the Hausdorff distance, so \eqref{triquadratic} proves sharpness.
\end{proof}

\section{Local minimizers and second variations}\label{secpoly}

We reduce local minimality to polygons and exclude four or more sides by moving vertices.

\begin{theorem}\label{localmain}
Let \(1<p\le2\).
\begin{enumerate}
\item Among planar convex bodies of perimeter \(L>0\), \(\Delta_L\) is the
only local minimizer of \(E_p(K)\) up to rigid motions and satisfies \eqref{stability}.
\item For any convex polygon \(K\) with vertices \(v_0,\ldots,v_{n-1}\)
in counterclockwise order, \(n\ge4\), there exist \(w_j\in\mathbb R^2\)
such that \(K_\varepsilon=\operatorname{conv}\{v_j+\varepsilon w_j:0\le j<n\}\) satisfies
\begin{align}
 \left.\frac{d}{d\varepsilon}P(K_\varepsilon)\right|_{\varepsilon=0}
 &=\left.\frac{d}{d\varepsilon}E_p(K_\varepsilon)\right|_{\varepsilon=0}=0,\notag\\
 \left.\frac{d^2}{d\varepsilon^2}E_p(K_\varepsilon)\right|_{\varepsilon=0}
 &<\frac{E_p(K)}{P(K)^p}
 \left.\frac{d^2}{d\varepsilon^2}P(K_\varepsilon)^p\right|_{\varepsilon=0}.
 \label{descent}
\end{align}
\end{enumerate}
\end{theorem}

We prove (2) for \(1\le p\le2\). By the reduction after \eqref{scalartrace}
it suffices to consider stationary polygons, where all vertex derivatives
of \(E_p(K)/P(K)^p\) vanish. For thin polygons with \(n\ge5\) we move
two adjacent vertices. Otherwise we use
\begin{equation}\label{rootmotion}
 v_j(z)=v_j+\frac{z\omega^j}{1-\omega},\qquad
 \omega=\begin{cases}-1,&n\ \text{even},\\
 -e^{i\pi/n},&n\ \text{odd},\end{cases}
 \qquad 0\le j<n .
\end{equation}
Here \(z\in\mathbb C\) and edge \(j\) changes by \(-z\omega^j\).

\medskip
\noindent\emph{First and second variations.}
For the graph and vertex motions below let \(f(x)\) be the outward
normal velocity and \(V_p(x)=A(K)^{-1}\int_K|x-y|^p\,dy\).
The first variation \(\mu\) of normalized area satisfies, for \(F\in C(\mathbb R^2)\),
\[
 \int_K F(x)\,d\mu(x)
 =\left.\frac d{d\varepsilon}
 \frac{\int_{K_\varepsilon}F(x)\,dx}{A(K_\varepsilon)}
 \right|_{\varepsilon=0}
 =\frac1{A(K)}\int_{\partial K}
 \left(F(x)-\frac{\int_K F(y)\,dy}{A(K)}\right)f(x)\,ds_x .
\]
Consequently
\begin{equation}\label{supportvariation}
\begin{aligned}
 &\left.\frac d{d\varepsilon}E_p(K_\varepsilon)\right|_{\varepsilon=0}
 =2\int_K V_p(x)\,d\mu(x)
 =\frac2{A(K)}\int_{\partial K}(V_p(x)-E_p(K))f(x)\,ds_x,\\
 &\left.\frac{d^2}{d\varepsilon^2}
 \big[A(K_\varepsilon)(E_p(K_\varepsilon)-E_p(K))\big]\right|_{\varepsilon=0}\\
 &\quad=2\left.\frac{d^2}{d\varepsilon^2}
 \int_{K_\varepsilon}(V_p(x)-E_p(K))\,dx\right|_{\varepsilon=0}
 +2A(K)\iint_{K\times K}|x-y|^p\,d\mu(x)\,d\mu(y).
\end{aligned}
\end{equation}
Indeed \(A(K_\varepsilon)\) cancels the denominator of the linear term.
By the strip formula, measure derivatives and difference quotients
converge weakly to \(\mu\) with bounded variation on a common compact set.
This justifies the product rule. Dominated convergence gives \(V_p\in C^1\) even at \(p=1\).
\begin{lemma}\label{polybound}
For \(1\le p\le2\), every local minimizer of \(E_p(K)\)
at fixed perimeter is a polygon.
\end{lemma}

\begin{proof}
Following Lamboley and Novruzi~\cite{LN}, set \(P(K)=1\).
Near an accumulation point of extreme points write the boundary as a
concave Lipschitz graph \(x_2=\varphi(x)\). Take an arbitrarily short
\(I=[a,b]\) with four points of \(\operatorname{supp}\lambda\) in its
interior, \(\lambda=-d^2\varphi/dx^2\). Take \(q(t)\not\equiv0\) of degree at most three with
\[
 \int_I t^j q(t)\,d\lambda(t)=0\quad(j=0,1,2),\qquad
 h(x)=\int_I(x-t)_+q(t)\,d\lambda(t).
\]
The three conditions allow such a polynomial, nonzero at some support point. Hence
\[
 \frac{d^2h}{dx^2}=q(x)\lambda|_I\ne0,\qquad h(x)=0\ (x\notin I),
 \qquad\int_I h(x)\,dx=\frac12\int_I(b-t)^2q(t)\,d\lambda(t)=0 .
\]
Since \(\lambda-\varepsilon q(x)\lambda|_I\ge0\) for small \(|\varepsilon|\),
\(\varphi(x)+\varepsilon h(x)\) preserves concavity and area. At a local
minimum rescale to unit perimeter. As \(p\ge1\) and
\(f(x,\varphi(x))\,ds=h(x)\,dx\), \eqref{supportvariation} and \eqref{neg} give
\[
 pE_p(K)A(K)\int_I
 \frac{\left|\frac{dh}{dx}(x)\right|^2}
 {\left(1+\left|\frac{d\varphi}{dx}(x)\right|^2\right)^{3/2}}\,dx
 \le 2\int_I \frac{\partial V_p}{\partial x_2}(x,\varphi(x))h(x)^2\,dx .
\]
The slope and the potential gradient are uniformly bounded.
Poincar\'e's inequality now gives \(1\le C|I|^2\), a contradiction.
\end{proof}

\medskip
\noindent\emph{Vertex motions.}
For continuous \(h:\partial K\to\mathbb C\) affine on each side, put
\[
 K_z=\operatorname{conv}\{v_j+zh(v_j):0\le j<n\},\qquad
 z=\xi_1+i\xi_2,\qquad
 \nabla_z=\frac{\partial}{\partial\xi_1}+i\frac{\partial}{\partial\xi_2},
 \quad \Delta_z=\sum_{k=1}^2\frac{\partial^2}{\partial\xi_k^2}.
\]
For a side of length \(\ell\), unit tangent \(\tau\), outward normal \(n\)
and endpoint velocity difference \(w\), the first two derivatives of
\(|\ell\tau+\varepsilon w|\) at zero are \(\tau\cdot w\) and \((n\cdot w)^2/\ell\).
Pulling back to \(\partial K\) gives, for \(F\in C^1(\mathbb R^2)\),
\[
 \frac d{d\varepsilon}\int_{K_\varepsilon}F(x)\,dx
 =\int_{\partial K} F(x+\varepsilon h(x))
 \det\!\left(h(x),\tau(x)+\varepsilon\frac{dh}{ds}(x)\right)ds_x .
\]
The kernel gradient is locally bounded and continuous off the diagonal,
so \eqref{supportvariation} gives \(C^2\) dependence on the vertices
while turns remain strict. Apply the formula to \(h(x),ih(x)\), with \(v_n=v_0\), to get
\begin{equation}\label{scalartrace}
\begin{aligned}
\left.\nabla_z\int_{K_z}F(x)\,dx\right|_{z=0}
 &=\int_{\partial K}\overline{h(x)}F(x)n(x)\,ds_x,\\
 \left.\Delta_z\int_{K_z}F(x)\,dx\right|_{z=0}
 &=\int_{\partial K}|h(x)|^2 n(x)\cdot\nabla F(x)\,ds_x\\
 &\quad+2\sum_{j=0}^{n-1}\Im\big(\overline{h(v_j)}h(v_{j+1})\big)
       \int_0^1 F((1-t)v_j+tv_{j+1})\,dt .
\end{aligned}
\end{equation}
At \(x=(1-t)v_j+tv_{j+1}\), \(0<t<1\), \(0\le j<n\), both determinants equal
\(\det(h(x),\frac{dh}{ds}(x))\,ds_x
 =\Im(\overline{h(v_j)}h(v_{j+1}))\,dt\).

For nonstationary \(K\) choose \(h\) so that
\(\left.\nabla_z(E_p(K_z)/P(K_z)^p)\right|_{z=0}\) lies on the positive imaginary axis.
For stationary \(K\) assume the strict inequality in \eqref{descent} along \(\xi_1\).
Adding \((a+it)v_j\) to \(h(v_j)\), with
\(a=-P(K)^{-1}\left.\partial_{\xi_1}P(K_z)\right|_{z=0}\),
makes both first derivatives vanish. The resulting polygon is similar to
\(K_z\) for \(z=\varepsilon/(1+(a+it)\varepsilon)\), so the second
derivative of the quotient is
\[
 \left.\left(\frac{\partial^2}{\partial\xi_1^2}
       -2t\frac{\partial}{\partial\xi_2}\right)
       \frac{E_p(K_z)}{P(K_z)^p}\right|_{z=0}.
\]
This is negative for large \(t>0\) or \(t=0\), respectively.

\medskip
\noindent\emph{Parallel motions.}
For real \(h\) and \(z=\varepsilon e\), \(|e|=1\), the projections onto
\(e^\perp\) are fixed, so section endpoints and area vary affinely.
For continuous \(\Phi\),
\begin{equation}\label{boundarytrace}
\begin{aligned}
 &\left.\frac{d^2}{d\varepsilon^2}
 \iint_{K_{\varepsilon e}\times K_{\varepsilon e}}\Phi(x-y)\,dx\,dy
 \right|_{\varepsilon=0}\\
 &\qquad=-\iint_{\partial K\times\partial K}
 \Phi(x-y)(h(x)-h(y))^2(n(x)\cdot e)(n(y)\cdot e)\,ds_x\,ds_y .
\end{aligned}
\end{equation}
For sections \([a_{-1},a_1],[b_{-1},b_1]\) at \(q,q'\) on \(e^\perp\),
the integral over their product is
\(-\sum_{i,j\in\{-1,1\}}ij\,G(a_i-b_j)\), where
\(\frac{d^2G}{dt^2}(t)=\Phi((q-q')e^\perp+te)\).
Differentiate twice under the integral over the projection squared,
using bounded endpoint speeds and \((n(x)\cdot e)\,ds_x=i\,dq\) on graph \(i\).

For even \(\Phi\) only disjoint height intervals contribute to \eqref{boundarytrace}.
Let \([\ell(x),u(x)]\) be the vertical section of
\(\operatorname{conv}\{(v_j,h(v_j)):0\le j<n\}\) above \(x\in K\).
For small \(z\), the integral over \(K_z\times K_z\) equals, up to an affine function of \(z\),
\[
 2\iint_{\substack{x,y\in K\\ \ell(x)>u(y)}}
 \Phi\big(x-y+(\ell(x)-u(y))z\big)
 (1+z\cdot\nabla\ell(x))(1+z\cdot\nabla u(y))\,dx\,dy .
\]
Indeed, the shear \((x,s)\mapsto(x+sz,s)\) preserves lower and upper
faces since both projected Jacobians stay positive. This gives the
displayed term for disjoint intervals in both orders. For intersecting
intervals put the larger lower endpoint \(s=\ell(x)\) first, giving
ties half weight in each order. The slice
\(\{y\in K:\ell(y)\le s\le u(y)\}\) and its tie set \(\{\ell(y)=s\}\)
translate by \(sz\) along with \(x\). Only the affine Jacobian
\(1+z\cdot\nabla\ell(x)\) remains.

\medskip
\noindent\emph{Stationarity on each side.}
Extending a side at \(v\) at unit speed gives perimeter derivative
\(1-\cos\beta\) for exterior angle \(\beta\). Only the other side \([v,w]\)
has normal speed, \((1-t)\sin\beta\) at \((1-t)v+tw\), \(0<t<1\).
The two extensions span the plane, so \eqref{supportvariation} gives
stationarity at both ends of each side in the form
\begin{equation}\label{polystation}
 |w-v|\int_0^1(1-t)
 \bigl(V_p((1-t)v+tw)-E_p(K)\bigr)\,dt
 =\frac{pA(K)E_p(K)}{2P(K)}\tan\frac{\beta}{2}.
\end{equation}

For decreasing kernels and unnormalized energies see~\cite[Theorem~3.5]{BCT}.

\medskip
\noindent\emph{The interaction term.}
We retain both moments by varying the mass of the measure.
\begin{lemma}\label{chainmoment}
Let \(\mu\) be a finite signed measure of mass zero supported in \(K\).
With the Steiner point as origin and the notation of \eqref{angular}, put
\[
 d=\frac2\pi\int_0^\pi w(\theta)\cos^2\theta\,d\theta
 =\frac2{3\pi}\int_{\partial K}(1+\tau_1(x)^2)\,ds_x .
\]
For \(1\le p\le2\) and \(s\in\mathbb R\),
\begin{equation}\label{score}
 \begin{aligned}
 &-\iint_{K\times K}|x-y|^p\,d\mu(x)\,d\mu(y)\\
 &\quad\ge\frac{\pi p\,d^{p-2}}{2^p}
 \left(\int_K x_1\,d\mu(x)+(2-p)s\,g_1(K)\right)^2\\
 &\qquad+(2-p)\left(2s\int_K V_p(x)\,d\mu(x)
 -\frac{8(2p-1)}7s^2 E_p(K)\right).
 \end{aligned}
\end{equation}
The last line has maximum
\(\frac{7(2-p)}{8(2p-1)E_p(K)}(\int_K V_p(x)\,d\mu(x))^2\).
If \(g_1(K)=0\), the first square is constant in \(s\).
\end{lemma}

\begin{proof}
The width identity follows from \eqref{angular} and
\(\int_0^\pi|\tau\cdot e_\theta|\cos^2\theta\,d\theta=2(1+\tau_1^2)/3\)
for \(|\tau|=1\).

For \(1<p<2\), integrating twice by parts in \eqref{neg} gives
\(p(p-1)D_{p-2}(f(t))=-D_p(\frac{df}{dt}(t))\ge0\)
for \(f\in C_c^\infty(0,1)\). Since \(|s|^{p-2}\) is integrable on
\([-1,1]\), positivity extends to \(L^2(0,1)\).
With \(\mathrm B(u,v)=\int_0^1 t^{u-1}(1-t)^{v-1}\,dt\), \(u,v>0\),
we have for \(0<t<1\), \(0\le s\le1\),
\[
 g(t)=\frac{[t(1-t)]^{(1-p)/2}}{\mathrm B((3-p)/2,(3-p)/2)},\qquad
 C=\int_0^1 |s-t|^{p-2}g(t)\,dt
 =\frac{\mathrm B((p-1)/2,(3-p)/2)}{\mathrm B((3-p)/2,(3-p)/2)} .
\]
Here \(\int_0^1 g(t)\,dt=1\) and \(g\in L^2(0,1)\).
For \(C\) only \(0<s<1\) needs proof. Set \(2t-1=(2s-1+u)/(1+(2s-1)u)\).
Pair \(u,-u\) for \(0<u<1\) and put \(v=4s(1-s)u^2/(1-u^2)\).
Before normalization we get \(\int_0^\infty v^{(p-3)/2}/(1+v)\,dv\).
Integrating from \(1/2\) to \(s\) gives
\[
 \begin{aligned}
 \int_0^1|s-t|^{p-2}(s-t)g(t)\,dt&=(p-1)C(s-1/2),\\
 \int_0^1|s-t|^{p-2}(t-1/2)g(t)\,dt&=(2-p)C(s-1/2).
 \end{aligned}
\]
At \(s=1\) concavity gives \((p-1)C/2\le2^{1-p}\).
By symmetry and the beta recurrence,
\[
 D_p(g(t))=2(p-1)C\int_0^1(t-1/2)^2g(t)\,dt=\frac{(p-1)C}{2(4-p)} .
\]
For a signed measure \(\nu\) of mass one on \([0,1]\), let
\(F(s)=\nu([0,s])-\int_0^s g(t)\,dt\), \(0\le s\le1\).
Integration by parts, including endpoint atoms, gives
\(\int_{[0,1]}f(t)(d\nu(t)-g(t)\,dt)=-\int_0^1\frac{df}{dt}(t)F(t)\,dt\)
for absolutely continuous \(f\). Completing the square gives
\[
 \begin{aligned}
 \frac{1}{p(p-1)}\iint_{[0,1]^2}|s-t|^p\,d\nu(s)\,d\nu(t)
 &=\frac{C}{2p(4-p)}-2C\int_0^1(s-1/2)F(s)\,ds-D_{p-2}(F(s))\\
 &=\frac{C}{4p(2-p)}-D_{p-2}\!\left(F(s)+\frac{s-1/2}{2-p}g(s)\right)\\
 &\le\frac{C}{4p(2-p)}
 -C\left(\int_{[0,1]}(s-1/2)\,d\nu(s)\right)^2 .
 \end{aligned}
\]
In the last step apply Cauchy's inequality for \(D_{p-2}\) against
\(g(s)\), using \(\int_0^1 F(s)\,ds=-\int_{[0,1]}(s-1/2)\,d\nu(s)\).

For a finite signed measure \(\nu\) of mass one on \(K\),
let \(m(\theta)=\int_K(x\cdot e_\theta-b(\theta)-w(\theta)/2)\,d\nu(x)\).
Since \(\frac2\pi\int_0^\pi(b(\theta)+w(\theta)/2)e_\theta\,d\theta=0\),
\(\frac2\pi\int_0^\pi m(\theta)\cos\theta\,d\theta=\int_K x_1\,d\nu(x)\).
Cauchy--Schwarz and Jensen with weight \(2\cos^2\theta\,d\theta/\pi\)
on \([0,\pi]\), then the duplication and reflection formulas, give
\[
 \begin{aligned}
 \frac2\pi\int_0^\pi m(\theta)^2w(\theta)^{p-2}\,d\theta
 &\ge d^{p-2}\left(\int_K x_1\,d\nu(x)\right)^2,\\
 \frac{(p-1)C}{2\int_0^\pi|\cos\theta|^p\,d\theta}
 &=\frac{p(2-p)}{2^p\sin(\pi p/2)}\ge2^{-p},
 \end{aligned}
\]
where \(\sin(\pi p/2)=1-2\sin^2(\pi(p-1)/4)\le1-(p-1)^2\).
Apply the interval bound to the image of \(\nu\) under
\((x\cdot e_\theta-b(\theta))/w(\theta)\) and integrate with weight
\(w(\theta)^p\,d\theta\) on \([0,\pi]\).
By \eqref{angular}, Lemma~\ref{projderiv} and \((p-1)C\le2^{2-p}\),
\[
 \iint_{K\times K}|x-y|^p\,d\nu(x)\,d\nu(y)
 +\frac{\pi p}{2^p}d^{p-2}\left(\int_K x_1\,d\nu(x)\right)^2
 \le\frac{2^{-p}E_p(K)}{(2-p)C_p}.
\]
For arbitrary mass multiply the right side by \(\nu(K)^2\), by homogeneity
and continuity at zero mass.
By \eqref{tentmoment} and \(z^p\ge1+p(z-1)\) for \(z\ge0\),
\[
 2^p C_p=\frac4{(p+1)(p+4)}\iint_{[0,1]^2}(x+y)^{p+1}\,dx\,dy
 \ge\frac{2(p+6)}{3(p+1)(p+4)} .
\]
Thus \(2^{-p}/C_p-(2-p)\le(5p-7)/2+15/(p+6)\le8(2p-1)/7\)
by convexity and comparison at \(p=1,2\).
Take \(d\nu(x)=d\mu(x)+(2-p)s\,dx/A(K)\) on \(K\) to obtain
\eqref{score}, including \(p=1,2\) by continuity.

For sharpness of \(7/8\) at \(p=1\) take \(K=K_{1/2}(a)\),
\(\mu=(\delta_{(0,0)}+\delta_{(1,0)})/2-dx/A(K)\).
As \(a\downarrow0\), \(E_1(K)\to7/30\), while
\(\int_K V_1(x)\,d\mu(x)\) and the left side of \eqref{score}
both tend to \(1/2-7/30=4/15\).
\end{proof}

\begin{lemma}\label{thinchain}
Let \(1\le p\le2\), \(\operatorname{diam}K=1\) and \(A(K)\le3/40\).
If a chain of the convex polygon \(K\) along a diameter has at least
three sides, moving two adjacent vertices in opposite directions
gives the strict inequality in \eqref{descent}.
\end{lemma}

\begin{proof}
Take this chain above the diameter \([0,1]\times\{0\}\).
Triangles on the diameter bound the vertical width by \(H=2A(K)\).
For \(z\in K\),
\[
 \frac{|\nabla V_p(z)|}{p(7/30)^{p-1}}\le(20/7)^{p-1},\qquad
 \frac{\left|\frac{\partial V_p}{\partial z_2}(z)\right|}{p(7/30)^{p-1}}
 \le\frac1{\sqrt3}\left(\frac{15H}{4}\right)^{(p-1)/2}.
\]
Indeed, for each unit vector \(e\),
\[
 \frac{e\cdot\nabla V_p(z)}p\le
 \frac1{A(K)}\int_K(e\cdot(z-w))_+|z-w|^{p-2}\,dw .
\]
The right side is log convex in \(p\). At \(p=2\) move \(z\) to the
support line. Lemma~\ref{projderiv} and
\(\int_0^1(1-x)T_t(x)\,dx=(2-t)/3\) give at most two thirds of the width.
For vertical \(e\), \(20H/7\le\sqrt{5H}/2\).
At \(p=1\) the integrand is at most one. For vertical \(e\), write
\(z-w=xe^\perp+ye\). In \(0<y<H\) the upper level set
\(|x|\le y/(2H)\) of \(y/\sqrt{x^2+y^2}\) has area \(H/2=A(K)\).
Thus the mean is at most
\[
 \frac2H\int_0^H\!\int_{-y/(2H)}^{y/(2H)}
 \frac y{\sqrt{x^2+y^2}}\,dx\,dy
 =2H\operatorname{arsinh}(1/(2H))
 \le\tfrac3{10}\operatorname{arsinh}(10/3)<1/\sqrt3 .
\]
Use concavity of \(\operatorname{arsinh}\) on \([0,\infty)\) and the
first four terms of \(\sinh(10/(3\sqrt3))>10/3\).

Suppose the strict inequality fails for all such motions.
Take three successive sides of lengths \(\ell_1,\ell_2,\ell_3\) with
projections \(u\ge0,\ v,w>0\) along a unit vector \(e\).
Put \(a=u+v,\ b=v+w,\ L=u+v+w\).
Take \(h(x)e^\perp\) with successive heights \(0,b,-a,0\), affine on
each side and zero elsewhere, with \(e^\perp\) outward.
Integration in the projected coordinate gives, even for \(u=0\),
\[
 \int_{\partial K}
 \big(h(x),(x\cdot e)h(x),h(x)^2\big)(n(x)\cdot e^\perp)\,ds_x
 =\left(0,-\frac{abL}6,\frac{abL}3\right).
\]
Hence \(A(K_{\varepsilon e^\perp})=A(K)\) and \(A(K)\int_K(x\cdot e)\,d\mu(x)=-abL/6\).

By Jensen, \eqref{projlower} and \(P(K)\ge2\),
\(E_p(K)/P(K)\ge(7/60)(7/30)^{p-1}\).
A side of length \(\ell\), projection \(q\) and height difference \(\Delta h\)
contributes \(q^2(\Delta h)^2/\ell^3\) to the perimeter second derivative.
Thus \eqref{supportvariation} and the reverse inequality in \eqref{descent} give
\[
 \begin{aligned}
 X(e)&=\frac{7H}{80Lab}\left(
 \frac{b^2u^2}{\ell_1^3}+\frac{(L+v)^2v^2}{\ell_2^3}
 +\frac{a^2w^2}{\ell_3^3}\right)\\
 &\le\frac1{p(7/30)^{p-1}}\left(\sup_{z\in K}e^\perp\cdot\nabla V_p(z)
 +\frac{3A(K)}{Lab}\iint_{K\times K}|x-y|^p\,d\mu(x)\,d\mu(y)\right).
 \end{aligned}
\]
The endpoint determinants vanish. We used the third integral above
and dropped the nonnegative perimeter square.

First take \(e=(1,0)\) and three consecutive sides projecting onto
\([c,c+L]\ni1/2\), the middle one over \(1/2\) if possible.
Their convex hull \(C\) supports \(\mu\) since area is fixed.
Let \(d\) be as in Lemma~\ref{chainmoment} for \(C\).
On \([c,1/2]\) the concave upper graph \(y=f(x)\) has slopes \(\ge-2H\)
and total rise \(\le H(1-2c)\), since \(f(c)\ge2cf(x)\). Reflect on
\([1/2,c+L]\). The closing chord has slope at most \(2H\) in modulus
by the secants to \(0,1\). Thus
\[
 \frac{3\pi d}2-4L
 =\int_{\partial C}(1-|\tau_1(x)|)^2\,ds_x
 \le(8H^4+2H)L,\qquad d<\frac{7\pi}{24}L .
\]
Indeed on slopes of modulus at most \(2H\) the integrand times
arclength is at most \(4H^4|dx|\), elsewhere at most \(|dy|\).
Here \(4+8H^4+2H<7\pi^2/16\) by \(\pi>157/50\).

Apply \eqref{score} on \(C\) with parameter zero. For the second line
pair the interaction and the middle term of \(X(e)\) by the
arithmetic--geometric mean inequality, with \(s=v/L\).
\[
 \begin{aligned}
 X(e)+\frac{\pi abL}{12Hd}\left(\frac{15d}7\right)^{p-1}
 &\le\frac1{\sqrt3}\left(\frac{15H}4\right)^{(p-1)/2},\\
 1&\ge\frac3{10}\left(\frac{\pi L}{6H}\right)^{p-1}
 \frac{(1+s)^2}s\left(\frac v{\ell_2}\right)^3 .
 \end{aligned}
\]
If the middle slope has modulus at most \(3/10\), then
\((v/\ell_2)^3>7/8\). Since \((L+v)^2\ge4ab\),
\(49H/(160L^2)\le X(e)\le1/\sqrt3\), whence
\(\pi L/(6H)>20/21\). The second line gives
\(1>(3/10)(20/21)\cdot4\cdot(7/8)=1\).

Every side over \(1/2\) has slope of modulus at most \(2H\le3/10\).
Thus, up to reflection, \(c=0,\ u>1/2\). The middle slope is
\(\le H/(u+v)\le2H\), hence \(-1/t\) with \(0<t<10/3\).
Concavity gives \(s=v/L<1-u\le tf(u)\le3t/20\). Thus
\[
 1>2\left(\frac{10\pi L}9\right)^{p-1}
 \frac{t^2(1+3t/20)^2}{(1+t^2)^{3/2}} .
\]
The endpoint test below gives \(t<6/5\), hence \(u>41/50\).

Let \(r\) be the slope of the first side, \(0\le r\le H/u<3/16\).
Project onto its normal \(e=(r,-1)/\sqrt{1+r^2}\). Denote the projections by
\(u_e,v_e,w_e\) and their sum by \(L_e\). The last two directions lie between
slope \(-1/t\) and the downward vertical. Thus
\[
 u_e=0,\quad L_e\le H\frac{1+rt}{\sqrt{1+r^2}},\qquad
 \min\{v_e/\ell_2,w_e/\ell_3\}
 \ge\frac{\min\{1,(1+rt)/\sqrt{1+t^2}\}}{\sqrt{1+r^2}}
 \ge\frac{1+rt}{(1+r^2)\sqrt{1+t^2}}
\]
by concavity of the cosine and Cauchy's inequality. With \(s=v_e/L_e\),
\eqref{neg} gives
\[
 (20/7)^{p-1}\ge X(e)\ge
 \frac{7(1+rt)}{80H(1+r^2)^2(1+t^2)^{3/2}}
 \left(\frac{(1+s)^2}{s^2}+\frac{s}{1-s}\right)
 >\frac4{(1+t^2)^{3/2}},
\]
since the parenthesis is at least \(4/s+1/(1-s)-1\ge8\).
Thus \(t>1/2\). Combining the two tests with \(10\pi L/9>20/7\) gives
\[
 1>8\frac{t^2(1+3t/20)^2}{(1+t^2)^3}>1 .
\]
For the strict lower bounds substitute the endpoints of
\([6/5,10/3]\) and \([1/2,6/5]\), respectively.
For \(k=3,6\) the derivative of \(t^2(1+3t/20)^2/(1+t^2)^{k/2}\)
has the sign of \(2/t^2+3/(5t)+2-k+3(4-k)t/20\), decreasing
on \((0,10/3]\).
\end{proof}

\noindent\emph{The two coordinate motions.}
In \eqref{rootmotion} write \(\ell_jt_j=v_{j+1}-v_j\),
\(|t_j|=1\), \(0\le j<n\), with indices modulo \(n\). For exterior angles \(\beta_j\) put
\begin{equation}\label{modes}
\begin{aligned}
 S&=\sum_{j=0}^{n-1}\frac1{\ell_j},&
 B&=A(K)\sum_{j=0}^{n-1}
 \frac{\tan(\beta_j/2)+\tan(\beta_{j+1}/2)}{\ell_j},\\
 \Lambda&=\sum_{j=0}^{n-1}\ell_jt_j\bar\omega^j,&
 U&=\sum_{j=0}^{n-1}t_j\bar\omega^j .
\end{aligned}
\end{equation}

\begin{lemma}\label{tracelemma}
Let \(K\) be stationary, \(P(K)=1\), with origin and \(d\) as in
Lemma~\ref{chainmoment}. Let \(\mu_k\) be the first variation of
normalized area in \(\xi_k\), \(k=1,2\). Put \(t(x)=|x-v_j|/\ell_j\)
on side \(j\) and \(\tau=0\) for even \(n\), \(\tau=\tan(\pi/(2n))\)
for odd \(n\). Then
\begin{equation}\label{fulltrace}
\begin{aligned}
 &\frac{A(K)}{pE_p(K)}
 \left.\Delta_z E_p(K_z)\right|_{z=0}\\
 &\quad=\frac1{2pE_p(K)}\int_{\partial K}
      \big((1-2t(x))^2+\tau^2\big)\nabla V_p(x)\cdot n(x)\,ds_x\\
 &\qquad+\frac{2A(K)}{pE_p(K)}
 \sum_{k=1}^2\iint_{K\times K}|x-y|^p\,d\mu_k(x)\,d\mu_k(y)
 -\tau\big(B-\Re(\Lambda\overline U)\big).
\end{aligned}
\end{equation}
For even \(n\), \eqref{fulltrace} holds at any perimeter without
stationarity. If \(P(K)=1\), \(K\) is stationary and
\(\Delta_z E_p(K_z)\ge\frac{99}{100}E_p(K)\Delta_z(P(K_z)^p)\)
at \(z=0\), then
\begin{equation}\label{hffinal}
 \begin{aligned}
 &A(K)\left(\frac{99}{100}S+\frac7{16}|U|^2\right)
 +\tau\big(B-\Re(\Lambda\overline U)\big)\\
 &\quad+\frac{2\pi A(K)d^{p-2}}{2^p E_p(K)}
 \left|\left.\nabla_z g_1(K_z)\right|_{z=0}
 -\frac{7p(2-p)}{16(2p-1)}g_1(K)U\right|^2\\
 &\qquad\le\frac1{2p E_p(K)}\int_{\partial K}
 \big((1-2t(x))^2+\tau^2\big)\nabla V_p(x)\cdot n(x)\,ds_x .
 \end{aligned}
\end{equation}
\end{lemma}

\begin{proof}
Since \(2/(1-\omega)=1-i\tau\),
\[
 h(x)=\omega^j\left(\frac{1-i\tau}{2}-t(x)\right),\qquad
 4|h(x)|^2=(1-2t(x))^2+\tau^2,\qquad
 \Im(\overline{h(v_j)}h(v_{j+1}))=-\tau/2 .
\]
On side \(j\), \(0\le j<n\), the mean velocity is \(-i\tau\omega^j/2\). Hence
\[
 \left.\nabla_z A(K_z)\right|_{z=0}=\tfrac{\tau}{2}\Lambda,\qquad
 \left.\nabla_z P(K_z)\right|_{z=0}=-U,\qquad
 \left.\Delta_z P(K_z)\right|_{z=0}=S .
\]
By \eqref{polystation} at both ends, the side sum in \eqref{scalartrace}
for \(F(x)=V_p(x)-E_p(K)\) is \(-\tau pE_p(K)B/2\).
Sum \eqref{supportvariation} over \(k=1,2\) and use stationarity,
\[
 \left.\nabla_z E_p(K_z)\right|_{z=0}
 =2\int_K V_p(x)\big(d\mu_1(x)+i\,d\mu_2(x)\big)=-pE_p(K)U .
\]
This proves \eqref{fulltrace}. For \(\tau=0\) the area derivative and
side sum vanish, and the identity is scale invariant.
For any perimeter,
\[
 \left.\frac{\Delta_z(P(K_z)^p)}{pP(K)^p}\right|_{z=0}
 =\frac{S}{P(K)}+\frac{p-1}{P(K)^2}|U|^2
 \ge\frac{n^2}{P(K)^2}.
\]
In \eqref{score} take for \(s\) the two components of
\(-7pU/(16(2p-1))\), respectively. Summing over \(k=1,2\) gives \eqref{hffinal}
since \(\int_K x_1\,d\mu_k(x)=\left.\partial_{\xi_k}g_1(K_z)\right|_{z=0}\)
and \(p(2-p)/(2p-1)\ge1-2(p-1)\).
\end{proof}

\section{The trace comparison and local minimality}\label{secquad}

We use \eqref{rootmotion}. For even \(n\) a translation gives alternating
heights \(1,0\). The upper and lower heights equal \(1,0\) on the
respective convex hulls and are affine on each remaining triangle.
For \(n=4\) the hulls are the diagonals.

\begin{proposition}\label{noquad}
Let \(1\le p\le2\) and let \(K\) be a convex polygon with \(n\ge4\)
sides. Suppose that \(n=4\) or
\(A(K)\ge(3/40)\operatorname{diam}(K)^2\).
If \(K\) is stationary, then
\begin{equation}\label{quadstrict}
 \left.\frac{\Delta_z E_p(K_z)}{pE_p(K)}\right|_{z=0}
 <\frac{99}{100}\left.\frac{\Delta_z(P(K_z)^p)}{pP(K)^p}\right|_{z=0}.
\end{equation}
For even \(n\) the same geometric hypotheses alone give
\[
 \left.\frac{\Delta_z E_p(K_z)}{pE_p(K)}\right|_{z=0}
 <\frac{25n^2}{28P(K)^2}.
\]
\end{proposition}

\begin{proof}
Lemma~\ref{tracelemma} bounds the perimeter trace below by \(n^2/P(K)^2\).
For \(n\ge5\) set \(P(K)=1\). Appendix~\ref{append} excludes
\eqref{hffinal} for odd \(n\) and bounds its right side by
\(31A(K)<25n^2A(K)/28\) for even \(n\), where \eqref{fulltrace} and \eqref{neg} suffice.

For \(n=4\) normalize the diagonal lengths by \(a+b=1\). We show
\[
 \left.\frac1p\Delta_z E_p(K_z)\right|_{z=0}
 \le\frac{10}{3^p(p+3)}\le\frac{100E_p(K)}{7P(K)^2}.
\]
The first inequality is strict for \(p<2\), the second for \(p>1\)
by \(P(K)\le2\) and \eqref{chordlower}.
Use coordinates \(axX+byY\) with origin at the diagonal intersection,
\(|X|=|Y|=1\), \(X\cdot Y=c=\cos\phi\), \(0<\phi\le\pi/2\).
Write the vertices as
\[
 A_i=((-1)^ix_i,0),\quad B_j=(0,-(-1)^jy_j),\quad
 x_0+x_1=y_0+y_1=1,\quad x_i,y_j>0,\quad i,j\in\{0,1\}.
\]
In \(K_z+z/2\) only the \(A_i\) move, by \(z\). Normalized area is \(2\,dx\,dy\).
For \((u,v)\in T=\{(u,v):u,v\ge0,\ u+v\le1\}\) put
\[
 t=1-u-v,\quad r_i=u+x_it,\quad s_j=v+y_jt,\quad
 L_{ij}(u,v)=|(-1)^iar_iX+(-1)^jbs_jY|.
\]
We claim that
\begin{equation}\label{quadenergy}
 E_p(K)=\frac8{(p+3)(p+4)}
 \iint_T\left(\sum_{\varepsilon\in\{-1,1\}}|auX+\varepsilon bvY|^p+
 \sum_{i,j=0}^1 x_i y_j L_{ij}(u,v)^p\right)\,du\,dv .
\end{equation}
For the disjoint intervals after \eqref{boundarytrace}, take barycentric coordinates
\((1-v-\lambda,v,\lambda)\) in \((A_i,B_{1-j},B_j)\) and
\((1-u-\sigma,u,\sigma)\) in \((B_j,A_{1-i},A_i)\).
The ordering is \(h=(1-v-\lambda)-(u+\sigma)>0\).
The distance is \(|(-1)^ia(u+x_ih)X+(-1)^jb(v+y_jh)Y|\)
and the density \(8x_i y_j\) counting both orders.
Integrate over \(0\le\lambda\le1-u-v-h\) and put
\((u,v,h)=\rho(U,V,1-U-V)\), \((U,V)\in T,\ 0<\rho\le1\).
The Jacobian \(\rho^2\) gives the second sum since
\(\int_0^1\rho^{p+2}(1-\rho)\,d\rho=1/((p+3)(p+4))\).

For \(z=a\xi X+b\eta Y\), recentering at \(b\eta Y\) replaces
\(x_i,y_j\) by \(x_i+(-1)^i\xi,y_j+(-1)^j\eta\) without changing area.
The remainder is locally affine, hence affine on \((0,1)^2\).
Central reflection sends \((x_0,y_0)\) to \((1-x_0,1-y_0)\), so the remainder is constant.
At \(x_0=y_0=1\), by continuity, \(K\) is a triangle. Up to sign,
\(K-K\) in diagonal coordinates consists of \(T,\ (1,1)-T\) and the
reflection of \(T\) across the first axis. In \eqref{difftriangle} the
middle triangle gives the second sum in \eqref{quadenergy}, the others the first.

The vector in \(L_{ij}(u,v)\) changes by \(tz\) and stays nonzero on \(T\).
As \(\nabla_z\xi,\nabla_z\eta\) are dual to \(aX,bY\), their scalar
product is \(-c/(ab\sin^2\phi)\). The product rule gives
\begin{equation}\label{quadnewtrace}
 \left.\frac{p+3}{8p}\Delta_z E_p(K_z)\right|_{z=0}
 =G_p(c)-\frac{2c}{pab(p+4)\sin^2\phi}
 \iint_T\sum_{i,j=0}^1(-1)^{i+j}L_{ij}(u,v)^p\,du\,dv ,
\end{equation}
where
\[
 G_p(c)=\iint_T\sum_{i,j=0}^1
 \left(t^2x_i y_j+\frac{2t(x_i v+y_j u)}{p+4}\right)
 L_{ij}(u,v)^{p-2}\,du\,dv .
\]

\medskip
\noindent\emph{A common projection.}
Put \(\bar r=u+t/2,\ \bar s=v+t/2,\ D(u,v)=|(a\bar r,b\bar s)|\).
We prove
\begin{equation}\label{mixedtent}
 \frac1{pab}\iint_T\sum_{i,j=0}^1(-1)^{i+j}L_{ij}(u,v)^p\,du\,dv
 \ge\frac{5c}{12}\left(\frac35\right)^{p-2}
 -(2-p)\iint_T\frac{t^2}{2D(u,v)}\,du\,dv .
\end{equation}
With the splits and lengths fixed, the derivative of the left side in \(c\) is
\[
 \iint_T\sum_{i,j=0}^1r_i s_j L_{ij}(u,v)^{p-2}\,du\,dv
 \ge\iint_T\sum_{i,j=0}^1r_i s_j(ar_i+bs_j)^{p-2}\,du\,dv
 \ge\frac5{12}\left(\frac35\right)^{p-2}.
\]
We used Jensen's inequality with total weight \(5/12\) and
\(\iint_T\sum_{i,j=0}^1r_i^2s_j\,du\,dv=1/4-x_0x_1/6\),
with the analogous formula for \(r_i s_j^2\).

At \(c=0\) set \(d_{ij}=|(ar_i,bs_j)|\le1\).
Since \(d_{00}^2+d_{11}^2=d_{01}^2+d_{10}^2\), integrate \eqref{powers}
for \(m=2\) at fixed sum from \(\max\{d_{00}^2,d_{11}^2\}\)
to \(\max\{d_{01}^2,d_{10}^2\}\). We get
\[
 \begin{aligned}
 \frac1p\left|\sum_{i,j=0}^1(-1)^{i+j}d_{ij}^p\right|
 &\le(2-p)|d_{00}+d_{11}-d_{01}-d_{10}|\\
 &=\frac{8(2-p)a^2b^2\bar r\bar s\,|r_0-r_1||s_0-s_1|}
 {(d_{00}d_{11}+d_{01}d_{10})\sum_{i,j=0}^1d_{ij}}
 \le\frac{(2-p)ab t^2}{2D(u,v)} .
 \end{aligned}
\]
Here \(|r_0-r_1|,|s_0-s_1|\le t\),
\(d_{i0}d_{1-i,1}\ge ab(r_i s_1+r_{1-i}s_0)\) by Cauchy's inequality
and \(\sum_{i,j=0}^1d_{ij}\ge4D(u,v)\) by convexity.
Integration from \(0\) to \(c\) proves \eqref{mixedtent}.

For \(G_1(c)\) put \(w_{ij}=|(-1)^ib\bar s X-(-1)^ja\bar r Y|/D(u,v)\).
In the interior of \(T\), projection onto the normal to the vector
in the numerator and Cauchy's inequality give
\[
 \frac{\sin\phi}{L_{ij}(u,v)}
 \le\frac{w_{ij}D(u,v)}{a^2\bar r r_i+b^2\bar s s_j}
 \le\frac{w_{ij}}{D(u,v)^3}
 \left(\frac{a^2\bar r^3}{r_i}+\frac{b^2\bar s^3}{s_j}\right).
\]
Each row and column of \((w_{ij})\) has squared norm two.
Since \(1-u/r\) and \((5-3u/r)^2\) are concave for \(r\ge u>0\),
Cauchy's inequality on rows and columns, followed by Jensen's inequality, gives
\[
\begin{aligned}
 \sum_{i,j=0}^1w_{ij}\frac{2t(x_i v+y_j u)+5t^2x_i y_j}{r_i}
 &=\sum_{i,j=0}^1w_{ij}\big[2v(1-u/r_i)+ty_j(5-3u/r_i)\big]\\
 &\le8v(1-u/\bar r)+2t(5-3u/\bar r)=\frac{4t+t^2}{\bar r}.
\end{aligned}
\]
Together with the symmetric estimate for \(s_j\) this gives
\begin{equation}\label{pairgain}
 \sin\phi\,G_1(c)\le\frac25\iint_T\frac{4t+t^2}{2D(u,v)}\,du\,dv .
\end{equation}

For \(k=a-b\) set
\(F(s)=\tfrac12\sum_{\varepsilon\in\{-1,1\}}(1+2\varepsilon ks+k^2)^{-1/2}\).
Integrating first over \(0\le t\le1-|u-v|\) and pairing \(u-v=\pm r\)
gives, for \(q\ge1\),
\[
 \iint_T\frac{t^q}{2D(u,v)}\,du\,dv
 =\frac{\sqrt2}{q+1}\int_0^1\frac{(1-r)^{q+1}}{\sqrt{1+r^2}}\,
 F\left(\frac{2r}{1+r^2}\right)dr
 \le\frac{\sqrt2}{q+1}\int_0^1\frac{(1-r)^{q+1}}{\sqrt{1+r^2}}\,dr .
\]
Indeed \(F(s)\) is nondecreasing with \(\int_0^1F(s)\,ds=1\).
For \(s=2r/(1+r^2)\) apply Chebyshev with decreasing weight
\((1-r)^q(1+r^2)^{3/2}/(2+2r)\), since \(3r/(1+r^2)<2/(1-r^2)\).

Using \((1+r^2)^{-1/2}\le1-r^2/2+3r^4/8\) in \eqref{pairgain}, we get
\[
 \sin\phi\,G_1(c)\le\frac{2909\sqrt2}{10080}<\frac1{\sqrt6},
 \qquad G_2(c)=\frac5{36},\qquad
 \iint_T\frac{t^2}{2D(u,v)}\,du\,dv\le\frac{\sqrt2}{12}.
\]
The integrand of \(3^{p-1}G_p(c)\) is log convex in \(p\).
Thus \(3^{p-1}G_p(c)\le(2-p)G_1(c)+3(p-1)G_2(c)\).
Since \((9/5)^{p-1}\ge(p+4)/5\), \eqref{quadnewtrace} and \eqref{mixedtent} give
\[
\begin{aligned}
 \left.\frac{(p+3)3^{p-1}\sin^2\phi}{8p}\Delta_z E_p(K_z)\right|_{z=0}
 &\le(2-p)\left(\frac{\sin\phi}{\sqrt6}+\frac{3^{p-1}c\sqrt2}{30}\right)
 +\frac{5(p-1)}{12}\sin^2\phi-\frac5{18}c^2\\
 &\le\frac5{12}\sin^2\phi+
 \frac{5c^2}{72}\big((2-p)(3+9^{p-1})-4\big)
 \le\frac5{12}\sin^2\phi .
\end{aligned}
\]
We used Cauchy's inequality with \((\sin\phi,3^{p-1}c/\sqrt3)\),
\(1/6+6/30^2<(5/12)^2\) and \(2s\le1+s^2\), then \(3^{p-1}\le2p-1\) and
\((2-p)(3+(2p-1)^2)=4-4(p-1)^3\).
By \eqref{quadnewtrace} equality holds exactly for \(p=2,\ c=0\).
\end{proof}

\begin{proof}[Proof of Theorem~\ref{localmain}]
By the reduction after \eqref{scalartrace}, (2) requires only the strict
inequality in \eqref{descent} at stationary polygons.
Proposition~\ref{noquad} gives it in some direction unless \(n\ge5\)
and \(A(K)<(3/40)\operatorname{diam}(K)^2\).
Then a diameter chain has at least three sides and Lemma~\ref{thinchain} applies.
Lemma~\ref{polybound} and (2) leave only triangles. Proposition~\ref{classes}
and Lemma~\ref{localtriangle} give (1) and exclude local minimizers at \(p=1\).
\end{proof}

\section{Proof of Theorem 1}\label{secmainproof}

We adjoin segments \(S\) of length \(L/2\) with \(E_p(S)=C_p(L/2)^p\).
Since \(\operatorname{diam}K\le L/2\), Blaschke's theorem and Cauchy's
formula give compactness up to translations. Dominated convergence,
Proposition~\ref{collapse} and uniform continuity of \(r^p\) on
\([0,L/2]\times[1,2]\) give joint lower semicontinuity in \(K,p\).

For \(1<p\le2\) Theorem~\ref{localmain} leaves only \(\Delta_L\) and \(S\).
Collapsing rhombi approach \(E_p(S)\) by \eqref{bench}. Thus
\begin{equation}\label{twoenergies}
 m(p,L)=\min\{C_p(L/2)^p,E_p(\Delta_L)\}.
\end{equation}
By \eqref{bench} the two values agree exactly when \eqref{pzero} holds.
The estimate \eqref{appchord} locates its unique root \(p_*\).
By \eqref{crossing}, \(\Delta_L\) minimizes exactly for \(p\ge p_*\), proving (1) and (2).

At \(p=2\), \eqref{pairid} and \eqref{bench} give
\(2I(K)/A(K)=E_2(K)\ge L^2/54\), with equality precisely for
equilateral triangles. This proves \eqref{polya}.\qed

\section{Uniform stability}\label{secstability}

We combine Lemma~\ref{localtriangle} with a sharp comparison near a segment.

\begin{theorem}\label{globalstability}
There is an absolute constant \(c>0\) such that for \(1<p\le2\) and
every planar convex body \(K\) of perimeter \(L>0\),
\[
 E_p(K)-m(p,L)\ge cL^{p-2}\inf_R\min\left\{
 \begin{array}{l}
 d_{\rm H}(K,R(\Delta_L))^2+L^2(p_*-p)_+,\\[2pt]
 d_{\rm H}(K,R([0,L/2]\times\{0\}))^2+L^2(p-p_*)_+
 \end{array}\right\}.
\]
Here \(R\) ranges over rigid motions.
Both powers are sharp.
\end{theorem}

\begin{proposition}\label{thinexact}
Let \(1<p\le2\), \(\operatorname{diam}K=1\) and \(0<A(K)=a\le1/50\).
Then
\[
 E_p(K)\ge E_p(K_{1/2}(a)),\qquad
 \frac{E_p(K)}{P(K)^p}\ge\frac{E_p(K_1(a))}{P(K_1(a))^p}.
\]
Up to rigid motions the respective equality cases are the rhombus
\(K_{1/2}(a)\) and the isosceles triangle \(K_1(a)\).
The latter also uniquely minimizes \(E_p(K)-C_p(P(K)/2)^p\).
\end{proposition}

\begin{proof}
With \(\lambda,\delta\) as in \eqref{thinparameters}, we first show that
\begin{equation}\label{perimloss}
 \begin{aligned}
 |E_p(K)-E_p(K_\lambda(a))-\delta|&\le36a\delta,\\
 -96a^2\sqrt\delta\le P(K)-P(K_\lambda(a))&\le72a\delta .
 \end{aligned}
\end{equation}
Indeed \(P(K_\lambda(a))=\sqrt{1+16a^2\lambda^2}+
\sqrt{1+16a^2(1-\lambda)^2}\).
The upper perimeter bound follows from \eqref{arc} and \eqref{tentgap}.
For the lower bound we join both ends of the diameter to both ends
of the middle section and use \eqref{profilebound}, since \(\sqrt{1+4z^2}\)
is \(8a\)-Lipschitz on \([0,2a]\).

For \(0\le x,s\le1\) and \(i\in\{-1,1\}\) interpolate the section endpoints by
\[
 z_i(x,s)=a\left[\left(\lambda-\frac{1-i}{2}\right)T_{1/2}(x)+sf_i(x)\right],
 \qquad \int_0^1 f_i(x)\,dx=0 .
\]
Thus the area stays \(a\) from \(K_\lambda(a)\) to \(K\).
For \(d\ge0\), \(z\in\mathbb R\), set
\[
 R_p(d,z)=(d^2+z^2)^{p/2}-d^p,\qquad
 M_p(a)=\max_{0\le x\le1}\int_0^1R_p(|x-y|,2a)\,dy
 =2\int_0^{1/2}R_p(r,2a)\,dr .
\]
The maximum occurs at \(1/2\) by monotonicity. We have
\[
 \int_{2a}^{1/2}r^{p-2}\,dr\le\frac{M_p(a)}{4pa^2}
 =\int_0^{1/2}\!\int_0^1(r^2+4a^2s)^{p/2-1}\,ds\,dr
 \le\int_a^{1/2}r^{p-2}\,dr+a^{p-1}.
\]
Here we use \(\max\{r,2a\sqrt s\}\le\sqrt{r^2+4a^2s}\le r+2a\)
and \(2^{p-1}\le p\), splitting the upper estimate at \(r=a\).
Direct integration gives \(M_2(a)=4a^2\) and
\(M_1(a)\le4a^2(1/2+\operatorname{arsinh}(1/(4a)))\le3a/10\)
since \(a\operatorname{arsinh}(1/(4a))\) increases by concavity
and the first four terms give \(\sinh(13/4)>25/2\). By H\"older, \(M_p(a)/p\) and \(C_p\) are log convex, so
\[
 \max\left\{\frac{10M_p(a)}{3a},\frac{30pC_p}7\right\}
 \le p(5/14)^{p-1}\le1
 \qquad(20a/3\le5/14,\ 5e<14).
\]

The energy in excess of its horizontal projection is
\[
 J(s)=\frac1{a^2}\iint_{[0,1]^2}
 \int_{z_{-1}(x,s)}^{z_1(x,s)}\!\int_{z_{-1}(y,s)}^{z_1(y,s)}
 R_p(|x-y|,z-w)\,dw\,dz\,dx\,dy .
\]
At \(s=0\) each endpoint potential is symmetric about \(x=1/2\) and satisfies
\[
 0\le\frac1a\int_{K_\lambda(a)}
 R_p(|x-y|,z_i(x,0)-w)\,dy\,dw\le M_p(a) .
\]
Indeed concavity and the fixed integrals of the two heights keep all
sections in \([-2a(1-\lambda),2a\lambda]\). There
\(\int_{-2a(1-\lambda)}^{2a\lambda}|z-w|\,dw\le2a^2\) and
\(R_p(d,z-w)\le |z-w|R_p(d,2a)/(2a)\) by convexity.
Subtract \(M_p(a)/2\) from each potential and pair \(x,1-x\).
By \eqref{profilebound} and the section calculation in \eqref{boundarytrace},
\[
 \begin{aligned}
 \left|\frac{dJ}{ds}(0)\right|
 &\le\frac{M_p(a)}2\sum_{i\in\{-1,1\}}\int_0^1|f_i(x)+f_i(1-x)|\,dx
 \le72M_p(a)\delta,\\
 \frac{d^2J}{ds^2}(s)
 &=-\sum_{i,j\in\{-1,1\}}ij\iint_{[0,1]^2}
 (f_i(x)-f_j(y))^2 R_p(|x-y|,z_i(x,s)-z_j(y,s))\,dx\,dy .
 \end{aligned}
\]

We majorize each kernel by \(R_p(|x-y|,2a)\), which is positive
semidefinite by \eqref{neg} applied to the difference of two copies of
\(g(x)\,dx\) at heights \(0,2a\), \(g\in L^2(0,1)\).
Dropping the cross term for \(i=j\) and using the weighted \(L^2\)
triangle inequality for \(i\ne j\) bounds each unsigned sum, hence
their absolute difference, by
\(2M_p(a)(\sum_{i\in\{-1,1\}}\|f_i\|_{L^2(0,1)})^2\le96M_p(a)\delta\).
The horizontal energy increases by \(\delta\), so Taylor's formula
gives \eqref{perimloss} since
\(|J(1)-J(0)|\le(72+48)M_p(a)\delta\le36a\delta\).

In \(K_\lambda(a)\) section \(x\) translates at speed \(aT_{1/2}(x)\).
For \(d=|x-y|>0\), \(x,y\in[0,1]\),
\(0<\frac{\partial^2 R_p}{\partial z^2}(d,z)
=p(d^2+(p-1)z^2)(d^2+z^2)^{p/2-2}\le pd^{p-2}\).
Thus
\[
 0<\frac1{pa^2}\frac{d^2}{d\lambda^2}E_p(K_\lambda(a))
 \le\iint_{[0,1]^2}|x-y|^{p-2}
 (T_{1/2}(x)-T_{1/2}(y))^2T_{1/2}(x)T_{1/2}(y)\,dx\,dy .
\]
Indeed the speeds differ almost everywhere and
\(|T_{1/2}(x)-T_{1/2}(y)|\le4d\) justifies differentiation.
By symmetry, \eqref{perimloss} and \eqref{profilebound}, only the rhombus minimizes \(E_p(K)\).

We treat both perimeter comparisons at once. Put
\[
 F_{p,b}(K)=E_p(K)-b(P(K)/2)^p,\qquad
 \frac{C_p}{1+16a^2}\le b\le C_p+2a .
\]
The enclosing rectangle gives \(2\le P(K)\le2+4a\). The derivative of \(b(P/2)^p\) on \([2,2+4a]\) is bounded by
\((7/30+4a)(1+2a)/2<1/6\). Thus \eqref{perimloss} gives
\begin{equation}\label{crossloss}
 \frac\delta{25}\le(1-48a)\delta
 \le F_{p,b}(K)-F_{p,b}(K_\lambda(a))
 \le2\delta+16a^2\sqrt\delta .
\end{equation}
The perimeter formula gives
\[
 \frac b{pa^2}\frac{d^2}{d\lambda^2}(P(K_\lambda(a))/2)^p
 \ge16C_p(1+16a^2)^{-5/2}\ge16C_p-160a^2 .
\]
Subtract the energy curvature using \(C_p=D_p(T_{1/2}(x))\).
For \(0\le x\le y\le1\),
\(16d^2-(T_{1/2}(x)-T_{1/2}(y))^2=16(1-2x)_+(2y-1)_+\). Thus
\begin{equation}\label{thincurvature}
 \begin{aligned}
 -\frac1{pa^2}\frac{d^2}{d\lambda^2}F_{p,b}(K_\lambda(a))
 &\ge512\int_0^{1/2}\!\int_{1/2}^1
 (y-x)^{p-2}x(1-y)(1-2x)(2y-1)\,dy\,dx-160a^2\\
 &\ge\frac89-160a^2>0 .
 \end{aligned}
\end{equation}
At \(p=2\) the integral with factor \(512\) is least and equals
\(512(\int_0^{1/2}x(1-2x)\,dx)^2=8/9\).
The first bound becomes an equality in the limit \(a\downarrow0\),
uniformly in \(p,\lambda\). The perimeter term tends to \(16C_p\).
For the energy, convergence is uniform off any strip \(|x-y|<\varepsilon\),
and the integrand before section averaging is bounded by \(16|x-y|^p\).

By symmetry, strict concavity and \eqref{crossloss}, only the two
reflected triangles minimize \(F_{p,b}(K)\).
Since \(C_p\le E_p(K_1(a))\le C_p+(2a)^p\) and
\(1\le(P(K_1(a))/2)^p\le1+16a^2\), we may take
\(b=C_p\) or \(b=E_p(K_1(a))/(P(K_1(a))/2)^p\).
In the latter case the minimum is zero.
\end{proof}

\begin{lemma}\label{segmentstability}
For \(1<p\le2\),
\begin{equation}\label{segmentlimit}
\begin{aligned}
 \lim_{a\downarrow0}\inf_{\substack{\operatorname{diam}K=1\\A(K)=a}}
 \frac{E_p(K)-C_p\,(P(K)/2)^p}{a^2}
 &=\lim_{a\downarrow0}\frac{E_p(K_1(a))-C_p\,(P(K_1(a))/2)^p}{a^2}\\
 &=\frac{32\big[16-4p(p-1)-2^{-p}(p^2+11p+16)\big]}
 {(p-1)(p+1)(p+2)(p+3)(p+4)} .
\end{aligned}
\end{equation}
Both limits are locally uniform in \(1<p\le2\).
The coefficient is positive for \(1<p\le3/2\), changes sign
exactly once on \((3/2,2)\) and equals \(-2/9\) at \(p=2\).
Moreover,
\[
 \lim_{\substack{p\downarrow1\\a\downarrow0}}
 \inf_{\substack{\operatorname{diam}K=1\\A(K)=a}}
 \frac{E_p(K)-C_p\,(P(K)/2)^p}{a^2\displaystyle\int_a^1 r^{p-2}\,dr}
 =\frac8{15} .
\]
For fixed \(1<p\le2\), a sequence with \(a\downarrow0\) attains the
coefficient in \eqref{segmentlimit} exactly when
\(\delta=o(a^2)\) and \(\lambda(1-\lambda)\to0\).
For any prescribed limit of \(\lambda\) in \eqref{thinparameters},
\(K_\lambda(a)\) gives the least second-order coefficient.
\end{lemma}

\begin{proof}
By \eqref{crossloss}, replacing \(K\) by \(K_\lambda(a)\) changes
\(F_{p,C_p}(K)\) by \(o(a^2)\) exactly when \(\delta=o(a^2)\).
By \eqref{thincurvature} the second derivative in \(\lambda\) of
\(F_{p,C_p}(K_\lambda(a))/a^2\) tends uniformly to \(-512p\) times the
double integral there. The values at \(\lambda=0,1\) agree. Thus for
\(\lambda\to\lambda_0\) the linear interpolation remainder adds
\(256p\lambda_0(1-\lambda_0)\) times that integral to the coefficient
for \(K_1(a)\). Subsequences give the optimality assertions.
For \(K_1(a)\) the three quadratic forms in \eqref{tri-form} are
\((t-1/2)^2+4a^2\) and, twice up to reversal,
\((1-t/2)^2+4a^2t^2\). The first integral increases by
\(M_p(a)=4pa^2\int_a^{1/2}r^{p-2}\,dr+O(a^{p+1})\)
by the bounds in Proposition~\ref{thinexact}. Expanding the two regular
terms and \(P(K_1(a))=2+8a^2+O(a^4)\) gives
\[
 \frac{F_{p,C_p}(K_1(a))}{a^2}
 =\frac{32p\left(\int_a^{1/2}r^{p-2}\,dr+\int_0^1t^2(1-t/2)^{p-2}\,dt\right)}
 {(p+2)(p+3)(p+4)}-4pC_p+O(a^{p-1}).
\]
Substitute \(s=1-t/2\) and integrate over \([1/2,1]\) to get \eqref{segmentlimit}
locally uniformly. As \((p,a)\to(1,0)\),
\(\int_a^1r^{p-2}\,dr\to\infty\) by Fatou's lemma and
\(\int_{1/2}^1r^{p-2}\,dr\le\log2\), giving the limit \(8/15\).

Since \(K_1(a)=S_s\) up to rigid motions for
\(s=\sqrt{1+16a^2}/2=1/2+4a^2+O(a^4)\), the coefficient in
\eqref{segmentlimit} is also \(2^{p+2}\) times the right derivative
in Lemma~\ref{triiso}. The bracket takes the values
\(13-139/(8\sqrt2)>0\) and \(-5/2\) at \(3/2\) and \(2\).
It decreases strictly since \(\log2<3/4\), \(2^{-p}\le1/2\) and
\[
 \frac d{dp}\left(16-4p(p-1)-2^{-p}(p^2+11p+16)\right)
 < -4(2p-1)+\frac{3p^2+25p+4}8=\frac38(p-1)(p-12)\le0 .
 \qedhere
\]
\end{proof}

\begin{proof}[Proof of Theorem~\ref{globalstability}]
Take \(L=1\) and include segments as in Section~\ref{secmainproof}.
By \eqref{twoenergies} and~\cite{BGTZ} at \(p=1\), the deficit is lower
semicontinuous. It vanishes only at \(\Delta_1\) for \(p\ge p_*\) and
at segments for \(p\le p_*\), up to rigid motions. Both distances are
at most \(1/2\), so compactness reduces the proof to these two families.

By \eqref{crossing}, \((E_p(\Delta_1)-2^{-p}C_p)/(p_*-p)\)
extends continuously and positively to \([1,2]\), giving both linear terms.
Near \(\Delta_1\) apply Lemma~\ref{localtriangle} uniformly for \(p\) near \([p_*,2]\).

Near a segment take \(p\le3/2\), since \(p_*<3/2\), and normalize the diameter to one.
For small \(a=A(K)\), Lemma~\ref{segmentstability} gives
\(E_p(K)-C_p(P(K)/2)^p\ge c_1a^2\) uniformly, by considering
\(p\to1\) and \(p\to p_0>1\). Since the vertical width is at most
\(2a\), extending each end of the diameter by \((P(K)-2)/4\le a\)
gives a segment of length \(P(K)/2\) within distance \(2a\).
Scaling back gives the constant \(c_1/4\).
For fixed \(p\ne p_*\) the distance squared to the minimizing family
alone admits the constant \(c\min\{1,4|p-p_*|\}\).

Sharpness follows from Lemma~\ref{localtriangle} for \(p\ge p_*\).
For \(p<p_*\), \(K_1(a)\) has least width \(2a\), distance at least
\(a\) from every segment and deficit \(O_p(a^2)\) by \eqref{segmentlimit}.
Use \(\Delta_1\) as \(p\uparrow p_*\) and the segment limit of rhombi
as \(p\downarrow p_*\). The two shapes remain a positive distance apart while
\(|E_p(\Delta_1)-2^{-p}C_p|=O(|p-p_*|)\), proving linear sharpness.
\end{proof}

\appendix

\section{Estimates for the second variation}\label{append}

We exclude \eqref{hffinal} for \(n\ge5\) by interpolation in \(p\) and \(\tau\).

\begin{lemma}\label{rayweight}
For each side \(e\) of length \(\ell\) with endpoint \(x_0\),
\[
 \int_e\left(\left(1-\frac{2|x-x_0|}{\ell}\right)^2-\frac7{20}\right)\nabla V_1(x)\cdot n(x)\,ds_x
 \le \frac{\ell^3}{2700A(K)} .
\]
\end{lemma}

\begin{proof}
Take \(e=[-1,1]\times\{0\}\) with \(K\) above it. For \(-1<s<1\),
\[
 A(K)\nabla V_1(s,0)\cdot n=\int_K\frac y{\sqrt{(s-x)^2+y^2}}\,dx\,dy .
\]
Above the highest point on the vertical axis, \(K\) lies, say, in \(x>0\).
Each nonempty left section at height \(y>0\) is \([-b,0]\) and contributes
half as much as \([-b,b]\). This is nonpositive since
\(\int_{-b}^b((s-x)^2+y^2)^{-1/2}\,dx\) decreases in \(|s|\), while
\(s^2-7/20\) increases and has negative mean on \([-1,1]\).

For \(x\ge0\) each ray \(1+x=w,\ y=tw\), \(t>0\), from \((-1,0)\)
meets \(K\) in \(1\le w\le b\) or misses it by convexity.
Using \(dx\,dy=w\,dw\,dt\), we bound the left side times \(A(K)\) by
\[
 \int_0^\infty t\sup_{b\ge1}T(b,t)\,dt,\qquad
 T(b,t)=\int_1^b\!\int_{-1}^1
 \frac{w^2(s^2-7/20)}{\sqrt{(s+1-w)^2+t^2w^2}}\,ds\,dw .
\]
It suffices to show
\begin{equation}\label{raybd}
 T(b,t)\le\frac{13}{30}\left(\log\frac1{6t}-\frac1{104}\right)_+
 \qquad(b\ge1,\ t>0),
\end{equation}
since \(\ell=2\) and
\(\frac{13}{30}\int_0^{e^{-1/104}/6}t\log(e^{-1/104}/(6t))\,dt
=13e^{-1/52}/4320<8/2700\).

With \(x=b-1\) write the distances from \((x,bt)\) to \((\pm1,0)\)
as \(W\mp v\). Then \(W>1,\ Wv=x,\ b^2t^2=(W^2-1)(1-v^2)\).
Integrating over \(-1\le s\le1\) and expanding \(\operatorname{arctanh}(1/W)\) gives
\[
\begin{aligned}
 \frac W{b^2}\frac{\partial T}{\partial b}(b,t)
 &=(1-3v^2)W^2+W(2x^2-b^2t^2-7/10)\operatorname{arctanh}(1/W)\\
 &=\left(v^2-\frac13\right)\sum_{k=1}^\infty\frac{4kW^{-2k}}{(2k+1)(2k+3)}
 -\frac1{30}\sum_{k=0}^\infty\frac{W^{-2k}}{2k+1}.
\end{aligned}
\]
The first series dominates \(4/(15W^2)\) times the second termwise.
Its coefficients decrease, so its product with \(W^2-1\) increases in \(W\).
At fixed \(t>0\), \(W\) increases in \(b\) by the triangle inequality and
\[
 v=\frac{W-\sqrt{1+t^2}}{W\sqrt{1+t^2}-1},\qquad
 \frac d{dW}\frac{W-\sqrt{1+t^2}}{W\sqrt{1+t^2}-1}
 =\frac{1-v^2}{W^2-1}.
\]
At any critical point with \(0\le x\le1\),
\(1/3<v^2\le1/3+W^2/8\le1/3+1/(8v^2)\), hence \(v^4<1/3\).
Thus \(v^2(1-v^2)>x(v^2-1/3)\), so \((v^2-1/3)/(W^2-1)\)
increases there. The two series then give a strict local minimum.
Therefore \(T(b,t)\le\max\{0,T(2,t)\}\) for \(1\le b\le2\).

Suppose \(0<t\le1/6\). On \(1\le x\le2\) both \(W/x=1/v\)
and \(W^2/x\) are convex, the former since \(W\) is convex and
\(W/x\) decreases, the latter by Cauchy's inequality.
As \(W^2<7/5,13/3\) at \(x=1,2\), respectively, convexity gives
\((W^2/3+W^4/8)/x^2<1\). Thus \(v^2>1/3+W^2/8\), so
\(T(b,t)\) increases on \([2,3]\). For \(x\ge2\) the coefficient
of \(W^{-2k}\), \(k\ge1\), is at most
\((8k/(3(2k+3))-1/30)/(2k+1)\le1/6\). Since \(W\ge x\),
\[
 \frac{\partial T}{\partial b}(b,t)
 \le\frac{b^2}{W}\left(-\frac1{30}+\frac1{6(W^2-1)}\right)
 \le\frac{(x+1)(6-x^2)_+}{30x(x-1)}
 \le\frac{(2-4(x-2))_+}{20}.
\]
Thus \(T(b,t)\le T(3,t)+1/40\) for \(b\ge2,\ 0<t\le1/6\).

For \(b\ge2\) we now use \(v=|(1+s)/w-1|\in[0,1]\) in place of \(s\). Then
\[
 T(b,t)=\int_0^1\frac{H(b,v)}{\sqrt{v^2+t^2}}\,dv,\quad
 H(b,v)=\sum_{\varepsilon\in\{-1,1\}}\int_1^{\min\{b,2/(1+\varepsilon v)\}}
 w^2\big(((1+\varepsilon v)w-1)^2-7/20\big)\,dw .
\]
At \(v=1\) take \(2/(1-v)=+\infty\). For \(0\le v\le1-2/b\),
\[
 H(b,v)=\frac2{15}\big((1-v)^{-3}+(1+v)^{-3}\big)
             -\frac25 v^2+\frac16\ge\frac{13}{30}
\]
by the binomial series. On the remaining interval,
\(\frac{\partial^2 H}{\partial v^2}(b,v)=2(b^5-2)/5+8/(5(1+v)^5)>0\).
Since \(H(b,1)=13(b^3-1)/60\) and
\(\int_0^1 H(b,v)\,dv=(1-b^2)/60\) by reversing the substitution,
\(\{v:H(b,v)<c\}\) is an interval in \([1-2/b,1]\) for \(0\le c\le13/30\).

For \(0\le s<t\) put \(z=(v^2+s^2)^{-1/2}\), allowing \(s=0\)
only for \(b=3,\ c=13/30\). The function
\((v^2+t^2)^{-1/2}=z/\sqrt{1+(t^2-s^2)z^2}\) is increasing and concave
in \(z\). Its secant \(\alpha z+\beta\) at the interval endpoints has
\(\alpha,\beta\ge0\) and lies below the graph inside and above it outside. Thus
\[
 \int_0^1\frac{H(b,v)-c}{\sqrt{v^2+t^2}}\,dv
 \le\alpha\int_0^1\frac{H(b,v)-c}{\sqrt{v^2+s^2}}\,dv
 +\beta\left(\frac{1-b^2}{60}-c\right)
\]
where for \(s=0\) the numerator is \(O(v^2)\) at zero.

For \(0<t\le1/6\) take \(b=3,\ c=13/30,\ s=0\).
By partial fractions and \eqref{logbound} with \(N=2\),
\[
 \int_0^1\frac{H(3,v)-13/30}{v}\,dv
 =\frac{837\log3-16\log2-982}{60}<-\frac{61}{50}.
\]
Both secant nodes in \(z=1/v\) lie in \([1,3]\). At \(z=1,3\) the secant therefore gives
\[
 \frac{61\alpha}{50}+\frac{17\beta}{30}
 =\frac6{25}(\alpha+\beta)+\frac{49}{150}(3\alpha+\beta)
 \ge\frac{36}{25\sqrt{37}}+\frac{49}{25\sqrt5}>\frac{89}{80}.
\]
Now \(\operatorname{arsinh}(1/t)+\log(6t)\) increases to
\(\operatorname{arsinh}6<5/2\) by the first four terms for \(\sinh(5/2)\).
Hence \(T(3,t)+1/40\le(13/30)\operatorname{arsinh}(1/t)-89/80+1/40\),
which gives \eqref{raybd} since \((13/30)(5/2)-89/80+1/40=-1/240\).
For \(t>1/6\) take \(b\ge2,\ c=0,\ s=1/6\).
Thus \(T(b,t)\le\alpha T(b,1/6)+\beta(1-b^2)/60\le0\).
\end{proof}

\begin{lemma}\label{fluxbound}
Suppose \(P(K)=1\), \(x=A(K)\ge(3/40)\operatorname{diam}(K)^2\).
Then \(2/125<x<2/25\). For \(1\le p\le2\) and \(\tau\ge0\),
the right side of \eqref{hffinal} is bounded above by
\begin{equation}\label{fluxestimate}
 (7/20+\tau^2)(58x+2/5)+\frac1{630x}\sum_{j=0}^{n-1}\ell_j^3 .
\end{equation}
\end{lemma}

\begin{proof}
We first reduce to \(p=1,2\). For \(y\) in the relative interior of a side
let \(\ell(y,\theta)=\max\{r\ge0:y+r e_\theta\in K\}\).
Polar coordinates about \(y\) give
\[
 \frac{p+1}p\,\nabla V_p(y)\cdot n(y)
 =\frac1x\int_0^{2\pi}(-n(y)\cdot e_\theta)_+\,
                   \ell(y,\theta)^{p+1}\,d\theta .
\]
Using \(E_p(K)\ge6(7/30)^p/((p+2)(p+3))\) from \eqref{chordlower}
gives a log convex bound in \eqref{hffinal} by H\"older's inequality.
Indeed \((p+2)(p+3)/(p+1)\) is log convex since
\(((p+1)/(p+2))^2+((p+1)/(p+3))^2\le(3/4)^2+(3/5)^2<1\).

By the divergence theorem,
\(\int_{\partial K}\nabla V_p(y)\cdot n(y)\,ds_y=p^2xE_{p-2}(K)\).
Indeed \(\Delta|y|^p=p^2|y|^{p-2}\) distributionally, since
the flux through a circle of radius \(r\) is \(2\pi p r^p\to0\).
At \(p=2\) the normal derivative is constant on each side, giving
\((3000/49)x(1/3+\tau^2)\). This suffices since \((3000/49)x<63x<58x+2/5\)
when \(x<2/25\). At \(p=1\) Lemma~\ref{rayweight} and
\((30/7)/2700=1/630\) reduce the proof to
\begin{equation}\label{ratioall}
 \frac{30x}7 E_{-1}(K)\le58x+2/5.
\end{equation}
For \(x\ge1/28\), Riesz rearrangement~\cite[Theorem~3.7]{LL} and
\(E_{-1}(B_r)=16/(3\pi r)\), \(\pi r^2=x\), from \eqref{chord} give
\(\frac{30x}7E_{-1}(K)\le\frac{160}7\sqrt{x/\pi}\le58x+2/5\).
Indeed \(58\sqrt x+2/(5\sqrt x)\) increases from a value above
\(160/(7\sqrt\pi)\).

Write \(K\) for the body rescaled to diameter one, \(a=A(K)\).
Then \(x=a/P(K)^2\) and \eqref{ratioall} is equivalent to
\(\frac38E_{-1}(K)\le203/(40P(K))+7P(K)/(200a)\).
By \eqref{arc} on each side of the diameter,
\[
 P(K)\le\min\{\pi,2(1+a+a^2)\},\qquad
 \frac1{4\pi}\ge x=\frac a{P(K)^2}\ge\max\left\{\frac a{\pi^2},\frac a{4(1+a+a^2)^2}\right\}.
\]
The last fraction increases up to \(a=1/3\) and then decreases.
Checking \(a=3/40,1/4,1/2\) gives \(2/125<x<2/25\)
and \(x>1/28\) for \(a\ge1/4\). Hence assume \(3/40\le a\le1/4\).

With diameter \([0,1]\times\{0\}\) and \(R=2a\), we use
\[
 \frac1{\sqrt{u^2+v^2}}
 \le\frac1{\max\{|u|,R\}}+
 \left(\frac1{\sqrt{u^2+v^2}}-\frac1R\right)_+ .
\]
By Lemma~\ref{projderiv} the normalized vertical lengths are averages
of tents, all rearranging to \(T_{1/2}(t)\). Applying Riesz to each pair,
we bound the first contribution by
\[
 2\int_0^1\!\frac{\int_0^{1-u}T_{1/2}(t)T_{1/2}(t+u)\,dt}{\max\{u,R\}}\,du
 =\frac83\int_0^1\!\frac{2(1-u)^3-(1-2u)_+^3}{\max\{u,R\}}\,du
 =\frac83\left(\log\frac2R-\frac56+R^2-\frac{R^3}2\right).
\]
For the second, centre horizontal sections on the vertical axis,
maximizing their overlaps at \(u=0\). The new body is convex of
width one with vertical lengths \(h(t)\). Apply Jensen's inequality
to the tent representation of \(h(t-1/2)/a\) on \([0,1]\), obtaining
\[
 A(K\cap(K+(u,v)))\le\int_{-1/2}^{1/2}(h(t)-|v|)_+\,dt
 \le\int_0^1(aT_{1/2}(t)-|v|)_+\,dt=\frac{(R-|v|)_+^2}{4a}.
\]
Thus the second contribution is at most
\[
 \frac1{4a^3}\int_0^R\left(1-\frac rR\right)
 \int_0^{2\pi}(R-r|\sin\theta|)^2\,d\theta\,dr
 =\frac{13\pi}6-\frac83 .
\]
Adding gives
\begin{equation}\label{diamlog}
 \frac38 E_{-1}(K)\le \log\frac1a-\frac{11}6+\frac{13\pi}{16}+4a^2(1-a).
\end{equation}
The bound required by \eqref{ratioall} decreases for
\(P(K)\le2(1+a+a^2)<\sqrt{145a}\). It suffices to show
\[
 G(a)=\frac{203a}{80(1+a+a^2)}+\frac7{100}(1+a+a^2)
 +a\left(\log a+\frac{11}6-\frac{13\pi}{16}-4a^2(1-a)\right)>0 .
\]
On \(0<a\le1/4\),
\[
 \frac{d^3G}{da^3}(a)=\frac{609a(4+6a-a^3)}{40(1+a+a^2)^4}
 +96a-24-a^{-2}\le157a-24-a^{-2}<0 .
\]
As in Lemma~\ref{projderiv}, the quadratic remainder in Taylor's
formula at \(b=1/10\), divided by \((a-b)^2\), decreases in \(a\).
Using \(3.14<\pi<22/7\) and \eqref{logbound} with \(N=2\) for
\(2,5/4\) gives \(2.302<\log10<2.303\), \(\log(5/2)>0.915\) and
\[
 G(b)>\frac1{3000},\qquad
 \left|\frac{dG}{da}(b)\right|<\frac1{200},\qquad
 \frac{G(1/4)-G(b)-(1/4-b)\frac{dG}{da}(b)}{(1/4-b)^2}>\frac1{20}.
\]
Thus \(G(a)>1/3000-|a-b|/200+(a-b)^2/20>0\).
\end{proof}

\begin{lemma}\label{corner}
For a convex polygon of perimeter one whose three longest sides have total
length \(1-t\), the quantity in \eqref{modes} satisfies \(B\ge2-(1-t)^2/2\ge3/2\).
\end{lemma}

\begin{proof}
For outward normals \(n_j\), take the inner product of
\(t_{j-1}-t_j=\tan(\beta_j/2)(n_{j-1}+n_j)\) with \(v_j-z\)
and sum over \(0\le j<n\). Then
\[
 \sum_{j=0}^{n-1}\lambda_j(v_j-z)\cdot n_j=1
 \quad(z\in\mathbb R^2),\qquad
 \lambda_j=\tan(\beta_j/2)+\tan(\beta_{j+1}/2).
\]
Minimize \(A(K)\sum_{j=0}^{n-1}\lambda_j/\ell_j\) over nonnegative
coefficients satisfying this identity. The displayed choice gives \(B\),
and an interior \(z\) gives compactness. At an extreme minimizer the three
constraints allow at most three positive coefficients. Their normals balance.
For two, both coefficients equal the reciprocal separation of the sides.
Their trapezoid gives \(2B\ge(\ell_i+\ell_j)(1/\ell_i+1/\ell_j)\ge4\).

For three, the normals span the plane by extremality. The supporting lines
enclose a triangle \(T\) with sides \(s_i\) and coefficients \(s_i/(2A(T))\),
\(1\le i\le3\), by the area formula. Let the retained lengths be \(r_i s_i\),
\(0<r_1\le r_2\le r_3\le1\). Each missing corner outside their convex hull
has area \(A(T)\) times the product of the two cut fractions.
The total over the three corners is affine in each segment position, hence
maximal at an endpoint placement covering at least two vertices. Thus
\[
 A(K)/A(T)\ge r_1+r_2-r_1r_2,\qquad
 1-t\ge\sum_{i=1}^3r_i s_i\ge(r_1+r_2)P(T)/2\ge\sqrt{r_1r_2}
\]
since \(s_1\le P(T)/2\) and \(P(T)\ge1\). Consequently
\[
 2B\ge(r_1+r_2-r_1r_2)(1/r_1+1/r_2+1)
 \ge4-r_1r_2\ge4-(1-t)^2 .\qedhere
\]
\end{proof}

\medskip
\noindent\emph{Comparison for \(n\ge5\).}
Set \(x=A(K)\). Dropping the square in \eqref{hffinal} leaves an affine
function of \(\tau\) for fixed \(\Lambda,U\), whereas \eqref{fluxestimate}
is convex. Test \(0\) for even \(n\), \(\tan(\pi/10)\) for \(n=5\), both
for odd \(n\ge7\). At \(\tau=0,\ n\ge6\), use \(\ell_j\le1/2\) and
\(x>2/125\). After division by \(x\) the upper bound is
\((7/20)(58+25)+(125/2)^2/2520<31<99S/100\).

For odd \(n\ge5\) put \(r=S-25\ge0\). We claim
\begin{equation}\label{oddsides}
 \sum_{j=0}^{n-1}\ell_j^3\le\frac7{144}+\frac{5r}{432},\qquad
 |\Lambda+U/4|^2\le\frac76+\frac{3r}{80}.
\end{equation}
For the first inequality, sum over \(0\le j<n\), taking \(\ell=\ell_j\) in
\(\frac5{432\ell}-\frac4{27}+\frac\ell2-\ell^3
=(\ell-1/6)^2(1/2-\ell)(\ell+5/6)/\ell\ge0\).

For the second let \(n=2m+1\). Order \(t_j\bar\omega^j\), \(0\le j<n\),
by angular distance \(d_0\le\cdots\le d_{n-1}\) from \(\Lambda+U/4\)
(the zero case is immediate), with corresponding lengths \(a_0,\ldots,a_{n-1}\).
Leave \(a_0\) unpaired and pair \(a_k,a_{n-k}\) for \(1\le k\le m\).

Each pair satisfies \(d_k+d_{n-k}\ge\gamma=\pi-\pi/n\).
Indeed the cyclic arguments advance by \(\gamma+\beta_{j+1}\).
Split their lifted period into \(m+1\) half-open turns centred at copies
of \(\arg(\Lambda+U/4)\). If \(d_k+d_{n-k}<\gamma\), the first \(k+1\)
occupy distinct turns and exclude any further direction within \(d_{n-k}\)
there. Each remaining turn contains at most two such directions since
\(d_{n-k}<\gamma\). Thus \(n-k+1\le k+1+2(m-k)=n-k\).

Decrease the two distances to sum \(\gamma\) and place the directions
on opposite sides of the axis. This can only increase the projection.
Put \(\rho=\sin^2(\pi/(2n))\) and \(h_k=4a_k a_{n-k}/(a_k+a_{n-k})\).
Cauchy's inequality with weights \(a_0+1/4\) and \(a_k+a_{n-k}\) gives
\[
\begin{aligned}
 |\Lambda+U/4|^2-\frac{3S}{80}
 &\le\frac54\left(a_0+\frac14+\sum_{k=1}^{m}
 \frac{|(a_k+1/4)+(a_{n-k}+1/4)e^{i\gamma}|^2}{a_k+a_{n-k}}\right)
 -\frac3{80}\left(\frac1{a_0}+\sum_{k=1}^{m}\frac4{h_k}\right)\\
 &\le\frac{103}{64}+\sum_{k=1}^{m}
 \left(\frac{5\rho}4-\frac{95-80\rho}{64}h_k-\frac{12-25\rho}{80h_k}\right)
 <\frac{11}{48}.
\end{aligned}
\]
Use \(\cos\gamma=2\rho-1\), \(1/a_0\ge5-25a_0/4\) and
\(\sum_{k=1}^{m}h_k\le1-a_0\) since \(h_k\le a_k+a_{n-k}\).
Each of the \(m\ge2\) terms is at most
\(5\rho/4-\sqrt{(19-16\rho)(12-25\rho)}/16<-265/384\)
by the arithmetic--geometric mean inequality and \(\rho\le(3-\sqrt5)/8<11/115\).
This proves \eqref{oddsides}.

\medskip
\noindent\emph{The upper endpoint.}
For \(25/77<\tau=\tan(\pi/10)<13/40\),
\((7/20+\tau^2)/\tau<80/57\) and \(1/(630\tau)<1/200\).
Divide \eqref{hffinal} by \(\tau\) and use
\(\Re(\Lambda\overline U)-7x|U|^2/(16\tau)
\le|\Lambda+U/4|^2/(1+7x/(4\tau))\).

By \eqref{oddsides} it suffices to prove
\[
 B+\frac{198}{65}(25+r)x-\frac{7/6+3r/80}{1+70x/13}
 -\frac1{200x}\left(\frac7{144}+\frac{5r}{432}\right)
 >\frac{80}{57}(58x+2/5).
\]
Let \(t\le2/n\) now be the sum of the two shortest sides.
The three longest have sum at most \(1-t\).
Thus \(r\ge4/t+9/(1-t)-25=(2-5t)^2/(t(1-t))\) by Cauchy.
Lemma~\ref{corner} and \(12t(1-t)\le(1+2t)^2\) give
\[
 B+\frac{\sqrt{3r}}{32}
 \ge 2-\frac{(1-t)^2}2+\frac{3(2-5t)}{16(1+2t)}
 =\frac{29}{16}+\frac{(1-4t)^2(1-t)}{16(1+2t)} .
\]
The left side minus the right side of the required inequality is concave in \(x\). At \(x=2/125,2/25\) it is at least
\(\min\{3/40+r/96,1/100+r/5\}-\sqrt{3r}/32>0\)
by the arithmetic--geometric mean inequality.

\medskip
\noindent\textsc{Declaration of AI use.}
We used ChatGPT to assist the long and finite computations and to revise the exposition.

\end{document}